%% file: main.tex
\documentclass{article}
\usepackage{geometry}
\usepackage[utf8]{inputenc}
\usepackage{amsmath}
\usepackage{amssymb}
\usepackage{amsthm}
\usepackage{graphicx}
\usepackage{tikz-cd}
\usepackage{url}

\graphicspath{{./images/}}

\usepackage{tikz}
\usetikzlibrary{trees, positioning}
\usetikzlibrary{shapes.misc}

\title{Cutting Resilient Split Trees}
\date{}

\newcommand*\samethanks[1][\value{footnote}]{\footnotemark[#1]}

\usepackage{authblk}
\usepackage{orcidlink}
\author[]{Cecilia Holmgren\thanks{Supported by the Wallenberg AI, Autonomous Systems and Software Program (WASP) funded by the Knut and Alice Wallenberg Foundation, the Ragnar Söderberg's Foundation and the Swedish Research Council.}\,\,\, \orcidlink{0000-0003-0717-4671}}
\author[]{Jacob Lundblad\samethanks\,\,\,\orcidlink{0009-0003-0032-5905}}

\affil[]{Department of Mathematics, Uppsala University, Sweden}

\numberwithin{equation}{section}
\theoremstyle{definition}

\newtheorem{remark}{Remark}[section]
\newtheorem{assumption}{Assumption}[section]

\theoremstyle{plain}
\newtheorem{lemma}{Lemma}[section]
\newtheorem{theorem}{Theorem}[section]
\newtheorem{corollary}{Corollary}[section]

\newcommand{\N}{\mathbb{N}}

\newcommand{\R}{\mathbb{R}}

\renewcommand{\P}{\mathrm{P}}
\newcommand{\E}{\mathbb{E}}
\newcommand{\G}{\mathcal{G}}
\newcommand{\Var}{\mathrm{Var}}
\newcommand{\Cov}{\mathrm{Cov}}

\usepackage{mathtools}

\newcommand{\ci}{c^{-1}}
\newcommand{\mui}{\mu^{-1}}
\newcommand{\Qi}{{Q_i}}
\newcommand{\Gammark}{\Gamma\left(\frac{r}{k}\right)}
\newcommand{\Gammarkp}{\Gamma\left(\frac{r}{k}+1\right)}

\begin{document}
\maketitle

\begin{abstract}
We study the $k$-cut number, the number of random cuts needed to destroy a rooted tree where each vertex is hit $k$ times before being removed, of random split trees. This generalises the $k=1$ case by Holmgren (2011). The general case requires a more technical approach, relying in particular on estimates of incomplete gamma functions. We do this by considering the number of $r$-records in the tree. Using a classical limit theorem for convergence of sums of triangular arrays to infinitely divisible distributions we show that the distribution of the suitably normalised number of $r$-records in random split trees is asymptotically weakly 1-stable and compute its characteristic function. From this we derive the corresponding statement for the $k$-cut number.
\end{abstract}

\section{Intro}
We consider the following procedure, first introduced by Cai, Holmgren, Devroye and Skerman in \cite{kcut_path_and_some_trees}. 
\begin{enumerate}
    \item In a rooted graph $G$ with $n$ vertices, set a cut-counter starting at 0 for each vertex.
    \item Choose a vertex uniformly at random to cut. Increase its cut-counter by 1.
    \item If the counter has reached a fixed number $k$, remove the vertex and all its descendants from the graph.
    \item If the root has been removed, stop. If it is still present, go back to step 2.
\end{enumerate}
The random number of times the graph has been cut when the procedure terminates is the \textbf{$k$-cut number} of the graph, denoted $\mathcal{K}(G)$.
A natural interpretation of the $k$-cut number is as a measure of the difficulty to destroy a resilient network. As an example, a botnet consists of a bot-master who controls a large network of compromised computers (bots). To counter the bot-master's ability to commit various cybercrimes one needs to remove bots from the network by fixing or destroying them, thus reducing the number of computers under the bot-master's control \cite{botnets}. Viewing the network as a graph, we can view the removal of a vertex as fixing (or destroying) the corresponding computer. If each computer takes $k$ attempts to fix, and each attempted fix aims at a uniformly chosen computer, the number of attempted fixes before the botnet is completely destroyed is exactly the $k$-cut number of the network. See Figure \ref{fig_botnet} for an illustration of a botnet.

\input{images/botnet}

The case $k=1$ corresponds to the standard cutting model introduced by {Meir and Moon} \cite{MEIR_Moon_CuttingDownRecursiveTrees_1974} which has been extensively studied for various classes of random and deterministic trees, and split trees in particular by Holmgren \cite{1cutHolmgren}. This paper will focus on the $k$-cut number in split trees, a large class of random trees of logarithmic height introduced by Devroye~\cite{devroye_universal_limit_laws_for_depths_in_random_trees_1998}. Cai and Holmgren \cite{Cai2018CuttingRN_kcut_CaiHolmgren} consider the $k$-cut model in complete binary trees, a case where the 1-cut case was previously calculated by Janson \cite{Janson_randomRecordsAndCuttingsInCompleteBinarytrees_2004_21}. In a similar fashion we aim to extend the results from the 1-cut case for split trees by Holmgren \cite{1cutHolmgren} to the $k$-cut model.
\color{black}

In \cite{kcut_path_and_some_trees} the $k$-cut number on a path is shown to converge, after a proper rescaling, to a distribution close to normal. In contrast, for the complete binary trees the rescaled $k$-cut number depends periodically on $\log n-\log\log n$, and different subsequences converge to different, non-normal limiting distributions. These limits are instead related to weakly 1-stable distributions and are characterised via their characteristic function.

Some results regarding the $k$-cut number in random trees have previously been derived by \textcolor{black}{Berzunza, Cai and Holmgren} \cite{berzunzaCaiHolmgren2020kcutmodeldeterministicrandom}. While mainly focusing on conditioned Bienaymé--Galton--Watson trees they also consider trees of logarithmic height and find the main asymptotic term for the number of 1-records (vertices cut once). These vertices also form the main contribution while considering the entire cutting process, and so this provides a first order result.

In this paper, we consider finer fluctuations and establish the convergence of the rescaled number of cuts to a weakly 1-stable distribution that extends the 1-cut case \cite{1cutHolmgren}. This more general case requires a more technical approach and relies on, among other tools, estimates of incomplete gamma functions. 

A standard tool for the analysis of the standard 1-cut process is to instead consider \textbf{records}, an equivalent model based on exponential clocks. This correspondence was introduced by Janson in~\cite{Janson_randomRecordsAndCuttingsInCompleteBinarytrees_2004_21}. A non-trivial extension of this for the $k$-cut model is to consider $r$-records~\cite{kcut_path_and_some_trees}. The number of $r$-records corresponds to the number of vertices that have been cut (at least) $r$ times, and summing these over $r$ from 1 to $k$ gives the $k$-cut number. The main theorems are thus first stated in terms of the number of $r$-records, and then, as a consequence, the $k$-cut number.

Before stating the main theorems of the paper we define records and split trees properly. 

\subsection{Records}
We use similar notation as in~\cite{kcut_path_and_some_trees}.
Let $T$ be a rooted tree and define $X := \mathcal{K}(T)$. We now associate to each vertex in $T$ an alarm clock, and cut the vertex when its clock rings. Formally, let $E_{r,v}$ for $r\geq 1$ and $v\in T$ be i.i.d. exponential random variables with expectation 1. For a vertex $v$ we consider the sum $Y_{r,v}:=\sum_{j=1}^r E_{j,v}$, which we can then interpret as the alarm clock by cutting the vertex $v$ at times ($Y_{r,v},r\geq 1$). This new model will also cut down the tree, but breaks down when counting the cuts since alarm clocks may ring for vertices that have already been removed from the tree, and so the resulting cut 'misses'. A cut of a vertex $v$ at time $Y_{r,v}$ is therefore only counted to the total $X$ if none of its ancestors (or itself) have already been cut $k$ times. Let $u\prec v$ denote that $u$ is an ancestor of $v$, we are then counting cuts where
\begin{equation}
    Y_{r,v}<\min_{u:u\prec v} Y_{k,u}
\end{equation}
for $r\leq k$. When this is true, the corresponding cut is made and we say that $v$ is an $r$-record. Letting $I_{r,v}$ be the corresponding indicator random variable and defining $X_r:=\sum_v I_{r,v}$ we now have that $X_r$ is the number of vertices that have been cut $r$ times. We can then conclude that the total number of cuts can be expressed using this construction by $X\stackrel{\mathcal{L}}{=}\sum_{r=1}^k X_r$, where $\stackrel{\mathcal{L}}{=}$ denotes equality in distribution.

\subsection{Split trees}
Split trees were introduced by Devroye in \cite{devroye_universal_limit_laws_for_depths_in_random_trees_1998} and generalise many types of (random) trees, such as binary search trees, $m$-ary search trees, quad trees, median of $(2k+1)-$trees, simplex trees, tries and digital search trees. They belong to the class of random trees that have height of order $\log n$ almost surely, and with high probability most vertices have depth roughly $\mui\log n$, where $\mui$ is a constant depending on the class of split trees. Formally, split trees are generated by the following algorithm.
We start with a skeleton tree $S_b$ being the infinite rooted $b$-ary tree (where each vertex has exactly $b$ children). We will then recursively distribute balls into the vertices of $S_b$ and use these balls to select a finite subtree of $S_b$, this subtree being the generated split tree. The number of balls $n$ in the tree is the cardinality of the tree. We let $C_v$ be the number of balls in vertex $v$, and $n_v$ the number of balls in the subtree rooted at $v$. Initially, there are 0 balls in the tree and at step $n$ a vertex $v\in S_b$ is included in the split tree if and only if $n_v>0$, i.e. there is some ball(s) either in $v$ or below it. If $C_v=n_v>0$, then $v$ has some balls, but no descendants of $v$ do. We then call $v$ a leaf (it is a leaf in the classical sense in the resulting split tree). For each vertex $v$ we associate an independent copy of the so-called split vector $\mathcal{V}=(V_1,\ldots, V_b)$ of probabilities $\sum_I V_i=1$ and $V_i\geq 0$; we call this specific copy $\mathcal{V}_v$. \textcolor{black}{We can assume that all $V_i$ are identically distributed, see \cite{devroye_universal_limit_laws_for_depths_in_random_trees_1998}. We let $V$ be a random variable with this distribution.} Let $s$, $s_0$ and $s_1$ be parameters of the family of split trees, where $s$ represents the maximum number of balls a vertex can hold. Now, add balls to the subtree rooted at $v$ as follows.
\begin{enumerate}
    \item If $v$ is a leaf and the vertex is not at maximum capacity, i.e. we have $C_v<s$, add the ball to $v$.
    \item If $v$ is a leaf and $C_v=s$, the ball cannot be placed in $v$ since it already holds the maximum number of balls. Instead, $s_0\leq s$ balls are kept in $v$ and the remaining $s+1-s_0$ balls are placed in the children of $v$. This is done by first placing $s_1$ balls in each child. Then the remaining $s+1-s_0-bs_1$ balls are distributed to the $b$ children by, independently for each of these balls, choosing a child according to the probability vector $\mathcal{V}_v$. The algorithm is then recursively performed for the subtree rooted at each child.
    \item If $v$ is not a leaf, it has already gone through the splitting process in step 2. The ball is then passed down to the subtree rooted at child $i$ with probability $V_i$. 
\end{enumerate}
From step 2 we get the natural restrictions on the integers $s_0$ and $s_1$ that for this algorithm to be well defined they must satisfy $0\leq s_0\leq s$ and $0\leq bs_1\leq s+1-s_0$. As an immediate consequence all internal vertices have $s_0$ balls and all leaves have between $\max\{1,s_1\}$ and $s$ balls in them.

One can alternatively define the same split trees using the subtree cardinalities $n_v$, see \cite{split_tree_survey_Holmgren}. With the same initial construction, deciding a subtree of $S_b$ to be the generated  split tree by including the vertices with $n_v>0$ it is directly clear that if one knows all $n_v$ one also knows the resulting tree. Given $n_v>s$ (so that $v$ is not a leaf) and the split vector $V_v$, the cardinalities $(n_{v_1},\ldots,n_{v_b})$ of the subtrees rooted at the $b$ children of $v$, denoted $v_1,\ldots,v_b$, are distributed as
\begin{equation}
    \text{Mult}(n_v-s_0-bs_1;V_1,\ldots,V_b)+(s_1,\ldots,s_1).
\end{equation}
\input{images/TIKZtree}
We will use the following assumptions.
\begin{assumption}\label{assumption_nonLattice_1}
    Assume that $\P(V=1)=0$ and as in \cite{1cutHolmgren} and \cite{NovelCharacteristicsHolmgren17} that
    $\P(V=0)=0$. For simplicity (as in \cite{1cutHolmgren} and \cite{NovelCharacteristicsHolmgren17}) we also assume that $-\log V$ is nonlattice.
    \end{assumption}
    Let $N$ be the number of vertices in the tree. Given these assumptions, it was shown in \cite[Theorem 2.1]{NovelCharacteristicsHolmgren17} that
    \begin{equation}\label{eq_temp_33}
        \E(N)=\alpha n+o(n)
    \end{equation}
    for a constant $\alpha$ and $\Var(N)=o(n^2)$.
    We will further assume, as in \cite{1cutHolmgren}, that this can be improved as follows:
    \begin{assumption}\label{assumption2}
        Assume that
    \begin{equation}
        \E(N)=\alpha n+O(n\log^{-1-\epsilon} n).
    \end{equation}
    \end{assumption}
    This assumption is true for most split trees. For instance it is true for $m$-ary search trees where the error term is either $o(\sqrt{n})$ or $O(n^{1-\epsilon})$, depending on how large $m$ is~\cite{MAHMOUDPittel_analysisOfTheSpaceOfSearchTreesUnderTheRandomInsertionAlgorithm}. Flajolet, Roux and Vallée showed in~\cite{FlajoletRouxVallee_DigitalTreesAndMemorylessSources} that for tries, the assumption holds in many cases (in particular if $-\log V$ is not too close to being lattice), but not all.

\subsection{Main result}
\begin{theorem}
    \label{mainTheorem}
    Let $T$ be a random split tree with cardinality $n$ satisfying Assumptions \ref{assumption_nonLattice_1} and \ref{assumption2}. Then the number of $r$-records in $T$ satisfies
    \begin{equation}
       \frac{k\Gamma(r)}{\alpha (k!)^{r/k}} \frac{(\mui \log n)^{\frac{r}{k}+1}}{n}\left(X_r(T)-f_{n,r,k}\right)\xrightarrow{d}-W_{r,k}
    \end{equation}
    where $f_{n,r,k}$ is a deterministic function in $n$ defined in \eqref{eq_fnrk_def}, and $W_{r,k}$ has a weakly 1-stable distribution. The characteristic function of $W_{r,k}$ is
    \begin{equation}
        \E\left(e^{itW_{r,k}}\right)=\exp\left(it\mui\Gammarkp(C_{r,k}-\log |t|)-\mui\Gammarkp\frac{\pi}{2}|t|\right)
    \end{equation}
    where
    \begin{equation}
       C_{r,k}:= -\log \mui - \log \Gammark -\frac{\sigma^2-\mu^2}{2\mu}+\Psi_{r/k}-\gamma, 
    \end{equation}
    $\Psi_{r/k}$ is a constant defined in Theorem \ref{theorem_convergenceOfArray}, $\alpha$ is the constant in~\eqref{eq_temp_33}, $\Gamma(\cdot)$ is the gamma function and $\gamma$ is the Euler-Mascheroni constant.
\end{theorem}

\begin{theorem}\label{mainTheorem2}
Let $T$ be as above, then the $k$-cut number of $T$ satisfies
    \begin{equation}
       \frac{k}{\alpha (k!)^{1/k}} \frac{(\mui \log n)^{\frac{1}{k}+1}}{n}\left(X(T)-\sum_{r=1}^k f_{n,r,k}\right)\xrightarrow{d}-W_{1,k}
    \end{equation}
\end{theorem}
For completeness we include the main result for the $k=1$ case \cite[Theorem 1.1]{1cutHolmgren}, which is now a special case of both Theorem \ref{mainTheorem} with $r=k=1$ and Theorem~\ref{mainTheorem2} with $k=1$. 
\begin{theorem}
Let $T$ be as in the above theorems. Then the 1-cut number of $T$ satisfy
\begin{equation*}
    \frac{\mu^{-2} \log^2 n}{\alpha n}\left(X(T)-f_{n,1,1}\right)\xrightarrow{d}-W_{1,1}    
\end{equation*}
where
\begin{equation*}
    f_{n,1,1}=\frac{\alpha n}{\mui \log n}+\frac{\alpha n \log\log n}{\mui \log^2 n}-\frac{\zeta n}{\mu^{-2} \log^2 n}+\frac{\alpha\sigma^2 n}{\log^2 n}
\end{equation*}
and $W_{1,1}$ has a weakly 1-stable distribution, with characteristic function
\begin{equation*}
    \E\left(e^{itW_{1,1}}\right)=\exp\left(-\frac{1}{2}\mui \pi |t|+it\mui(C_{1,1}- \log|t|)\right),
\end{equation*}
where
\begin{equation*}
    C_{1,1}=-\log\mui +2-\gamma-\frac{\sigma^2-\mu^2}{2\mu}.
\end{equation*}
\end{theorem}
\begin{remark}
    The consistency of these theorems depends in part on showing that the constant $\Psi_{r/k}$ in Theorem~\ref{mainTheorem} simplifies to $2$ when $r=k=1$. This is shown in Lemma \ref{lemma_Psi_is_2}.
\end{remark}
\begin{remark}
    The deterministic term $f_{n,1,1}$ and the constant $C_{1,1}$ are not exactly as presented in \cite[Theorem 1.1]{1cutHolmgren}. This discrepancy comes from the choice of $f_{n,r,k}$, where constant order terms can be moved to the triangular array and thus contribute to the final $C_{r,k}$ instead. 
\end{remark}
\subsection{Structure of the paper}
The paper is structured as follows. In Section 2 we introduce some necessary notation and collect some preliminary results that we use throughout the paper. In particular we review the general convergence theorem by Kallenberg \cite[Theorem 15.28]{Kallenberg_2nd_edition_24}, as well as some results regarding split trees and the required renewal theory.

In Section 3 we prove that the rescaled number of $r$-records can be written as a triangular array of random variables. This is done by first finding the probability that a vertex is an $r$-record, and then, by calculating the corresponding covariances, summing this over all vertices.

In Section 4 we show that the array of random variables obtained in Section 3 has a limiting distribution and obtain its characteristic function. This relies on classical results on convergence to infinitely divisible distributions and the proof focuses on a number of technical lemmas needed for these results to be applicable.

In Section 5 we prove the technical lemmas needed in Section 4. We also include an appendix containing the definitions and needed results for gamma functions as well as integrals needed in the proofs in Section 5.
\section{Preliminaries}
\subsection{The convergence theorem for triangular arrays.}
The following convergence theorem \cite[Theorem 15.28] {Kallenberg_2nd_edition_24} by Kallenberg is the main tool to prove the convergence results in Theorem \ref{mainTheorem} and Theorem \ref{mainTheorem2}. We include it for completeness.
\begin{theorem}\label{Theorem_Kallenberg}
    Let $(\xi_{nj})$ be a null array of random vectors in $\R$, let $\xi$ be $\text{id}(a,b,\nu)$, and fix any $h>0$ with $\nu\{|x|=h\}=0$. Then $\sum_j \xi_{nj}\xrightarrow{d}\xi$ iff these conditions hold:
    \begin{itemize}
        \item $\sum_j \mathcal{L}(\xi_{nj})\xrightarrow{v}\nu$ on $\Bar{\R}\setminus \{0\}$;
        \item $\sum_j \Var\left(\xi_{nj}\mathbf{1}[|\xi_{nj}|\leq h]\right)\to a+\int_0^h x^2d\nu(x)$;
        \item $\sum_j \E(\xi_{nj}\mathbf{1}[|\xi_{nj}|\leq h])\to b-\int_h^1 xd\nu(x)$.
    \end{itemize}
\end{theorem}
\subsection{Some more notation and results for split trees}
First, let
\begin{equation}\label{eq_mu_def}
    \mu:=b\,\E(-V\log V),\quad \sigma^2:=b\,\E(V\log^2 V)-\mu^2.
    \end{equation}
For a vertex $v$ at depth $d(v)$ we let $W_{j,v}$, $j\in\{1,\ldots,d(v)\}$ be the i.i.d. random variables given by the split vectors associated to each vertex on the path from the root to $v$. In particular $W_{j,v}$ have the same distribution as $V$. We define $\tau_{i,v}:=-\sum_{j=1}^i \log W_{j,v}$. We will consistently omit the vertex index and instead just write $\tau_j$ since the choice of vertex does not affect the distribution, it only depends on the depth $j$.
We define the exponential renewal function
\begin{equation}
    U(t):=\sum_{i=1}^\infty b^i \P(\tau_i\leq t)=\sum_{i=0}^\infty F_i.\label{renewalFunction_U(t)}
\end{equation}
The asymptotics of $U(t)$, given Assumption~\ref{assumption_nonLattice_1}, follow from \cite[Theorem VI.5.1]{Asmussen1987apa}, dealing with nonprobability measures, and is given by
\begin{equation}
    U(t)=(\mui + o(1))e^t\quad\text{as }t\to\infty.\label{renewalFunctionAsymptotics_U(t)=exp}
    \end{equation}
As done in \cite{NovelCharacteristicsHolmgren17} we define
\[W(x):=\int_0^x e^{-t}(U(t)-\mui e^t)\,dt,\]
which in \cite[Corollary 3.2]{NovelCharacteristicsHolmgren17} is shown to exhibit the asymptotic behaviour
\begin{equation}
    W(x)=\frac{\sigma^2-\mu^2}{2\mu^2}-\mui+o(1)\quad\text{as }x\to\infty.
\end{equation}

The notation used is mostly the same as in \cite{1cutHolmgren}, but there are exceptions. 
    For a vertex $v\in T$ the subtree rooted at $v$ is denoted $T_v$. We let $n_v$ be the number of balls and $N_v$ the number of vertices in $T_v$. We will use the notation
\begin{equation}
    m:=\mui \log n.
\end{equation}
For $1\leq i\leq b^L$ we let $v_i$ be the vertices at depth $L$ in $T$, where $L:=\lfloor\beta\log_b \log n\rfloor$ for some constant $\beta$. The subtree rooted at a vertex $v_i$ is then $T_{v_i}$, but for brevity we instead use
\begin{equation}
    T_{i}:=T_{v_i},\quad n_i:=n_{v_i},\quad N_i:=N_{v_i}
\end{equation}
and also define $m_i:=\mui \log n_i$. When considering these subtrees, we need the notion of depth in the subtree. The root of the subtree is at level $L$, so we define $d_i(v):=d(v)-L$. We define 'good' and 'bad' vertices. A vertex $v\in T$ is 'good' if
\begin{equation}
    \mui\log n-\log^{0.6} n\leq d(v)\leq  \mui\log n+\log^{0.6} n
\end{equation}
and 'bad' otherwise. For the subtree $T_i$ we have the corresponding notion. A vertex $v\in T_i$ is 'good' if
\begin{equation}
    \mui\log n_i-\log^{0.6} n_i\leq d_i(v)\leq  \mui\log n_i+\log^{0.6} n_i
\end{equation}
and 'bad' if it is not 'good'.
Holmgren showed in 
\cite[Theorem 1.2]{NovelCharacteristicsHolmgren17} that the expected number of vertices outside of the strip $m\pm \log^{0.5+\epsilon} n$ is $O(n/\log^\delta n)$ for any constant $\delta$ and arbitrary $\epsilon>0$. We will in particular use that this implies that the expected number of bad vertices in $T$ is $O(n/\log^3 n)$ (and the corresponding version for $T_i$).

In some calculations we need to use that subtrees are most likely not arbitrarily small. Specifically, for large enough constant $s$,
\begin{equation}\label{eq_bound_n_i}
    \sum_{i\in\{1,\ldots,b^L\},n_i\leq nb^{-sL}} n_i \leq b^L \frac{n}{b^{sL}}=O\left(\frac{n}{\log^3 n}\right)
\end{equation}
which bounds the number of balls belonging to subtrees rooted at level $L$ such that the subtree is smaller than $n b^{-sL}$.

    The total path length of a rooted tree is the sum of all distances to the root. For a tree $T$ its total path length is denoted $\Upsilon(T)$. Again from \cite{NovelCharacteristicsHolmgren17} it follows that for a split tree $T$ with cardinality $n$
    \begin{equation}\label{eq_expectation_path_length}
        \E\left(\Upsilon(T)\right)=\mui\alpha n\log n +nr(n)
    \end{equation}
    where $r(n)=o(\log n)$ and in fact converges to a constant $\zeta$ by \cite[Corollary 5.1]{HolmgrenBroutain_TotalPathLength} using Assumption \ref{assumption2}.

    Throughout the paper $\Gamma(\cdot)$ will denote the gamma function, $\Gamma(\cdot,\cdot)$ the upper incomplete gamma function, $\gamma(\cdot,\cdot)$ the lower incomplete gamma function, $Q(\cdot,\cdot)$ the regularised upper incomplete gamma function and $Q^{-1}(\cdot,\cdot)$ the inverse of the regularised upper incomplete gamma function. Definitions of these are given in Appendix~\ref{appendix}.

    For a sequence of random variables $(Y_n)_{n\geq 0}$ and deterministic $(a_n)_{n\geq 0}$ we say that $Y_n=o_p(a_n)$ if $Y_n/a_n\xrightarrow{p}0$ as $n\to\infty$. We also say that $Y_n=O_{L^p}(a_n)$ if $\left(\E(Y_n^p)\right)^{1/p}\leq C a_n$ for some constants $C$ and $p$ (in most cases we use $p=1$).

    We define $\Omega_L$ as the $\sigma$-field generated by $\{n_v,\,d(v)\leq L\}$ and $\mathcal{G}_j$ as the $\sigma$-field generated by $\{W_{r,v},r\in [j]\}$ for all vertices $v$ with $d(v)=j$.

\section{Expressing the number of records as a sum of triangular arrays}
Aiming to follow the methodology in the 1-cut case for split trees \cite{1cutHolmgren} and the $k$-cut case for complete binary trees \cite{Cai2018CuttingRN_kcut_CaiHolmgren}, we begin by considering the indicator of a given vertex $v$ being an $r$-record, restricting the analysis to some subtree $T_i$. The number of records in the subtree depends on the random variable $Y_{k,v_i}$ indicating the cutting time of the root of the subtree, given that no vertices above $v_i$ have been removed from the tree before it. The vertex $v_i$ is at depth $L$ and so we let $\Lambda_i:=\Lambda_{v_i}$ be a random variable distributed as the minimum of $L+1$ Gamma($k,1$) random variables. Conditioning on $\Lambda_i$ is then a conditioning on the cutting time of the root of the subtree rooted at $v_i$. Let $\gamma(\cdot,\cdot)$ denote the lower incomplete gamma function (see Appendix~\ref{appendix} for full definition) and let $B_{i,j}$ be the Bell polynomial, see e.g. \cite{Comtet}. Let $I_{r,v}$ be the indicator random variable of $v$ being an $r$-record. Recall that $d_i(v)=d(v)-L$ is the depth of $v$ in the subtree $T_i$.
\begin{lemma}\label{Lemma_expectation_of_Indicator}
For all subtrees $T_i$ rooted at $v_i$ with $d(v_i)=L$ and $v\in T_i$ we have
     \begin{equation}
         \begin{aligned}
                       \E\left(I_{r,v}|T_i,\Lambda_i\right)=&\frac{d_i(v)^{-r/k}}{\Gamma(r)}\Bigg[\frac{(k!)^{r/k}}{k}\gamma\left(\frac{r}{k},\frac{d_i(v)\Lambda_i^k}{k!}\right)\\
    &+\frac{(k!)^{r/k}}{k}d_i(v)^{-1}\gamma\left(\frac{r+k}{k},\frac{d_i(v)\Lambda_i^k}{k!}\right)\\
    &+\sum_{j=1}^k\frac{(-1)^j(k!)^\frac{j+r}{k}}{kj!}d_i(v)^{-j/k}\gamma\left(\frac{r+j}{k},\frac{d_i(v)\Lambda_i^k}{k!}\right)\\
    &+\sum_{j=1}^k\sum_{q=j}^k \frac{\theta(j,q) (k!)^{\frac{jk+q+r}{k}}}{k}d_i(v)^{-q/k}\gamma\left(\frac{jk+q+r}{k},\frac{d_i(v)\Lambda_i^k}{k!}\right)\Bigg]\\
    &+O\left(d_i(v)^{-\frac{1+r}{k}-1}\right)
         \end{aligned}
     \end{equation}
 for constants
 \begin{equation*}
    \theta(j,q):=\frac{(-1)^j}{\left((k-1)!\right)^j}\sum_{i=0}^q \frac{(-1)^{q-i} }{i! (q-i)!}B_{i,j}\left(\rho_1,\ldots,\rho_k\right)
\end{equation*}
where $\rho_l=\frac{(-1)^l}{k+l}$ for $1\leq l\leq k-1$ and $\rho_k=\frac{1+(-1)^k}{2k}$.     
\end{lemma}
For a later application we introduce the following notation, which would allow us to write the dominating behaviour of the above expression in a quicker way. We state this as a corollary. Define
\begin{equation}
    \psi^*(s,z)=\frac{s^{-r/k}(k!)^{r/k}}{\Gamma(r) k}\gamma\left(\frac{r}{k},\frac{s z^k}{k!}\right).
\end{equation}
With this definition we can write a weaker version of the above lemma as follows.
\begin{corollary}\label{corollary_expectation_indicator_leading_term}
With $T_i$ and $v$ as in Lemma~\ref{Lemma_expectation_of_Indicator}, we have
    \begin{equation*}
         \E\left(I_{r,v}|T_i,\Lambda_i\right)=\psi^*(d_i(v),\Lambda_i)+O(d_i(v)^{-r/k-1/k}).
       \end{equation*}
\end{corollary}
\begin{proof}[Proof of Lemma \ref{Lemma_expectation_of_Indicator}]
    For a vertex $v\in T_i$ (the tree rooted at a vertex $v_i$) its height in this tree is $d_i(v)$. Conditioning on $Y_{k,v_i}=y_i$ for some constant $y_i$ we need both $Y_{r,v}<y_i$ and $Y_{r,v}<Y_{k,u}$ for any ancestor $u$ of $v$, for $v$ to be a record. By definition $Y_{r,v}=\sum_{j=1}^r E_{j,v}$ where the $E_{j,v}$ are i.i.d. Exp(1) random variables. So the $Y_{k,u}$ are i.i.d. Gamma($k,1$) random variables and $Y_{r,v}$ is a Gamma($r,1$) random variable independent from everything else. (For the relation between exponential distributions and Gamma distributions, see \cite[Theorem 2.1.12]{Durrett2010ProbabilityTA}.) The density function of the Gamma distribution Gamma($r,1$) is
    \begin{equation}\label{eq_Gamma_density_Q}
        g_r(x)=\begin{cases}
            \frac{x^{r-1}e^{-x}}{\Gamma(r)}\quad\text{for }x\geq 0,\\
            0\quad\text{for }x< 0.
        \end{cases}
    \end{equation}
    From this we get that $\P(\text{Gamma}(r,1)>x)=Q(r,x)$ where $Q(\cdot,\cdot)$ is the regularised upper incomplete gamma function (see Appendix~\ref{appendix} for a full definition). The expectation of the indicator random variable of $v$
 being an $r$-record is then
 \begin{align}
     \E\left(I_{r,v}|T_i,\Lambda_i\right)&=\int_0^{\Lambda_i}g_r(x)\P(\text{Gamma}(k,1)>x)^{d_i(v)-1}dx\nonumber\\
     &=\int_0^{\Lambda_i}\frac{x^{r-1}e^{-x}}{\Gamma(r)}Q(k,x)^{d_i(v)-1}dx.
 \end{align}

Rewriting the integral
  \begin{equation}\label{eq_tobeintegrated}
  \begin{aligned}
      & \int_0^{\Lambda_i}\frac{x^{r-1}e^{-x}}{\Gamma(r)}Q(k,x)^{d_i(v)-1}dx\\
      &=\int_0^{\Lambda_i}\frac{x^{r-1}}{\Gamma(r)}\exp\left(-\frac{d_i(v)x^k}{k!}\right)\frac{e^{-x}}{Q(k,x)}  \left(\exp\left(\frac{x^k}{k!}\right)Q(k,x)\right)^{d_i(v)}dx.
  \end{aligned}
  \end{equation}
 We now investigate the integrand, noting that $r$, $k$ and $d_i(v)$ are non-negative integers. By Lemma \ref{expansion_lemma_1}
 \begin{equation}\label{eq_expanded_expression}
 \begin{aligned}
     \frac{e^{-x}}{Q(k,x)}  \left(\exp\left(\frac{x^k}{k!}\right)Q(k,x)\right)^{d_i(v)}=&1+\frac{x^k}{k!}+\sum_{j=1}^k \frac{(-1)^jx^j}{j!}+\sum_{j=1}^k \sum_{q=j}^{k} \theta(j,q) \,d_i(v)^{j}x^{jk+q}\\&+O\left(x^{k+1}+d_i(v)^{k+1}x^{(k+1)^2}+d_i(v)x^{2k+1}\right),
      \end{aligned}
 \end{equation}
 for constants
 \begin{equation*}
    \theta(j,q):=\frac{(-1)^j}{\left((k-1)!\right)^j}\sum_{i=0}^q \frac{(-1)^{q-i} }{i! (q-i)!}B_{i,j}\left(\rho_1,\ldots,\rho_k\right)
\end{equation*}
where $\rho_l=\frac{(-1)^l}{k+l}$ for $1\leq l\leq k-1$ and $\rho_k=\frac{1+(-1)^k}{2k}$ and $B_{i,j}$ denotes the Bell polynomial, see e.g. \cite{Comtet}.
 For $p\geq 0$:
\begin{equation}
    \int_0^{\Lambda_i}x^{r-1}x^p\exp\left(-\frac{d_i(v)x^k}{k!}\right)dx=\frac{(k!)^{\frac{p+r}{k}}}{k}d_i(v)^{-\frac{p+r}{k}}\gamma\left(\frac{p+r}{k},\frac{d_i(v)\Lambda_i^k}{k!}\right).\label{eq_gammaIntegral}
\end{equation}
Using \eqref{eq_expanded_expression} to rewrite \eqref{eq_tobeintegrated} and integrating term by term using \eqref{eq_gammaIntegral} proves the lemma whenever the expansion \eqref{eq_expanded_expression} is valid. Set $x_0=d_i(v)^{-\frac{1}{k+1}}$, then by Lemma~\ref{expansion_lemma_1}, if $\Lambda_i< x_0$ we are done. If $\Lambda_i\geq x_0$ the integral over $[x_0,\Lambda_i]$ needs to be handled separately. Using that the upper incomplete gamma function is decreasing and the identity \cite[8.4.10]{NIST} we have
\begin{align*}
    \int_{x_0}^{\Lambda_i}\frac{x^{r-1}e^{-x}}{\Gamma(r)}\,Q(k,x)^{d_i(v)-1}\,dx \leq Q(k,x_0)^{d_i(v)-1}
     =\left(1-e^{-x_0}\sum_{j=k}^{\infty}\frac{x_0^j}{j!}\right)^{d_i(v)-1}.
\end{align*}
Using that $1-y\leq e^{-y}$ and $0\leq x_0\leq 1$ this is bounded by
\[\exp\left(-e^{-x_0}\sum_{j=k}^{\infty}\frac{x_0^j}{j!}\right)^{d_i(v)-1}\leq \exp\left(-e^{-1}\frac{x_0^k}{k!}\right)^{d_i(v)-1}=\exp\left(-\frac{(d_i(v)-1)x_0^k}{e\,k!}\right).\]
 This is small and can be absorbed by the error term. Similarly, consider
\[ \int_{x_0}^{\Lambda_i}x^{r-1}x^p\exp\left(-\frac{d_i(v)x^k}{k!}\right)dx\leq \exp\left(-\frac{d_i(v)x_0^k}{2\,k!}\right)\int_0^\infty x^{p+r-1}\exp\left(-\frac{d_i(v)x^k}{2k!}\right)dx, \]
where we split the exponential part into two factors, one is bounded using the domain boundary, and the other is kept in the integral. 
The remaining integral is bounded (compare to the definition of the gamma function), which when combined with $\exp\left(-\frac{d_i(v)x_0^k}{2k!}\right)$ being sufficiently small shows that the integral over $[x_0,\Lambda_i]$ is absorbed by the error term.
\end{proof}

Before proceeding we need a few tools. 
The following lemma will be needed in the proofs below. It is similar to \cite[Lemma 4.1]{Cai2018CuttingRN_kcut_CaiHolmgren}, and consists of a more general statement and the particular cases that we will need later. 
See Appendix~\ref{appendix} for definitions of the upper incomplete gamma function $\Gamma(\cdot,\cdot)$, the lower incomplete gamma function $\gamma(\cdot,\cdot)$, and $\Gamma(\cdot,\cdot,\cdot)$.
\begin{lemma}\label{Lemma_incompleteGammaBoundsExpectation}
        Recall that $\Lambda_1$ is distributed as the minimum of $L+1$ independent Gamma($k,1$) random variables. Let $a$ be a constant and $x_1$ and $x_2$ real numbers (for our purposes dependent on $n$). Then
    \begin{equation}\label{eq_lemma3.2_1}
        \E\left(\Gamma\left(a,\frac{x_1 \Lambda_1^k}{k!}\right)\right)=O(L x_1^{-1}),
    \end{equation}
    \begin{equation}\label{eq_lemma3.2_2}
        \E\left(\Gamma\left(a,\frac{x_1 \Lambda_1^k}{k!},\frac{x_2 \Lambda_1^k}{k!}\right)\right)=O(L (x_1-x_2) x_1^{-2}),\quad\text{if }a<1,
    \end{equation}
        \begin{equation}
        \E\left(x_1^{-a}\Gamma\left(a,\frac{x_1 \Lambda_1^k}{k!}\right)-x_2^{-a}\Gamma\left(a,\frac{x_2 \Lambda_1^k}{k!}\right)\right)=O(L (x_1-x_2)x_1^{-2}x_2^{-a}),\quad\text{if }a<1.\label{eq_lemma3.2_3}
    \end{equation}
    In particular, for good vertices $v$,
\begin{equation}\label{eq_lemma3.2_4}
    \gamma\left(a,\frac{d_i(v)\Lambda_i^k}{k!}\right)=\gamma\left(a,\frac{m_i\Lambda_i^k}{k!}\right)+O_{L^1}\left(\textcolor{black}{Lm_i^{-1}}\right)
\end{equation}
for $a>0$ and
\begin{equation}\label{eq_lemma3.2_5}
    \gamma\left(a,\frac{d_i(v)\Lambda_i^k}{k!}\right)=\gamma\left(a,\frac{m_i\Lambda_i^k}{k!}\right)+O_{L^1}\left(\textcolor{black}{Lm_i^{-1.4}}\right)
\end{equation}
for $0<a<1.$
Also, 
    \begin{equation}\label{eq_lemma3.2_6}
        \E\left(\Gamma\left(a,\frac{m_i\Lambda_1^k}{k!}\right)\right)=O(Lm^{-1}),
    \end{equation}
    \begin{equation}\label{eq_lemma3.2_7}
        \E\left(\Gamma\left(a,\frac{m_i\Lambda_1^k}{k!},\frac{m \Lambda_1^k}{k!}\right)\right)=O(L^2m^{-2}),\quad\text{if }a<1,
    \end{equation}
        \begin{equation}\label{eq_lemma3.2_8}
        \E\left(m_i^{-a}\Gamma\left(a,\frac{m_i\Lambda_1^k}{k!}\right)-m^{-a}\Gamma\left(a,\frac{m \Lambda_1^k}{k!}\right)\right)=O(L^2m^{-a-2}),\quad\text{if }a<1.
    \end{equation}    
\end{lemma}
\begin{proof}
    We have that
    \begin{equation}
        \P(\Lambda_1>x)=\P(\text{Gamma}(k,1)>x)^{L+1}=Q(k,x)^{L+1}
    \end{equation}
    so the density of $\Lambda_1$ is
    \begin{equation}
        g_{\Lambda_1}(x)=\begin{cases}
            \frac{L+1}{\Gamma(k)}e^{-x}x^{k-1}Q(k,x)^L\quad\text{if }x\geq0\\
            0\quad\text{if }x<0.
        \end{cases}
    \end{equation}
    Using that $Q(k,x)\leq 1$ and the bound $\Gamma(a,z)\leq\Gamma(a)e^{-z}$ for $0\leq a\leq 1$ and $0\leq z$ we have
    \begin{equation}
        \begin{aligned}
        \E\left( \Gamma\left(a,\frac{x_1 \Lambda_1^k}{k!}\right)\right)&=\int_0^{\infty}\Gamma\left(a,\frac{x_1 x^k}{k!}\right) g_{\Lambda_1}(x)\,dx\\
        &\leq O(L)\int_0^\infty x^{k-1}\exp\left(-\frac{x_1x^k}{k!}\right)\,dx\\
        &=O(Lx_1^{-1}).            
        \end{aligned}
    \end{equation}
    As in \cite[eq (4.14)]{Cai2018CuttingRN_kcut_CaiHolmgren} we get for $a\geq 1$ that
    \begin{align}
        \E\left( \Gamma\left(a,\frac{x_1 \Lambda_1^k}{k!}\right)\right)\leq O(L)\int_0^\infty x^{k-1}\exp\left(-\frac{x_1 x^k}{k!}\Gamma(a+1)^{-\frac{1}{a}}\right)d x=O(Lx_1^{-1})
    \end{align}
    and we have shown \eqref{eq_lemma3.2_1}. For the next equation we similarly have
    \begin{equation}
         \E\left(\Gamma\left(a,\frac{x_1 \Lambda_1^k}{k!},\frac{x_2 \Lambda_1^k}{k!}\right)\right)=\int_0^\infty \Gamma\left(a,\frac{x_1 x^k}{k!},\frac{x_2 x^k}{k!}\right)g_{\Lambda_1}(x) \,dx.\label{eq_temp_3}
    \end{equation}
    When $0\leq a \leq 1$ the function $e^{-x}x^{a-1}$ is decreasing. Assuming without loss of generality that $0< x_1 < x_2$ we get the bound
    \begin{equation}
        \begin{aligned}
        \Gamma\left(a,\frac{x_1 x^k}{k!},\frac{x_2 x^k}{k!}\right)&=\int_{\frac{x_1 x^k}{k!}}^{\frac{x_2 x^k}{k!}} e^{-y} y^{a-1}\,dy\\
        &\leq \frac{x^k}{k!}(x_2-x_1)\left(\frac{x_1 x^k}{k!}\right)^{a-1}\exp\left(-\frac{x_1 x^k}{k!}\right)\\
        &=(x_2-x_1) x_1^{a-1}(k!)^{-a}x^{ak}\exp\left(-\frac{x_1 x^k}{k!}\right). 
        \end{aligned}
    \end{equation}
    Substituting this inequality into \eqref{eq_temp_3} and integrating yields \eqref{eq_lemma3.2_2}.
    Now note that
    \[x_1^{-a}\Gamma\left(a,\frac{x_1 \Lambda_1^k}{k!}\right)-x_2^{-a}\Gamma\left(a,\frac{x_2 \Lambda_1^k}{k!}\right)=(x_1^{-a}-x_2^{-a})\Gamma\left(a,\frac{x_1 \Lambda_1^k}{k!}\right)+x_2^{-a}\Gamma\left(a,\frac{x_1 \Lambda_1^k}{k!},\frac{x_2 \Lambda_1^k}{k!}\right).\]
    Using this, \eqref{eq_lemma3.2_3} follows from \eqref{eq_lemma3.2_1} and \eqref{eq_lemma3.2_2}. We move on to the particular cases.

     Let $\hat{m_i}:=m_i-\log^{0.6}n_i$. For $s_1$, $s_2$ and $s_3$ such that $s_3\leq \min\{s_1,s_2\}$ one has
 \begin{align*}
     |\gamma(a,s_1)-\gamma(a,s_2)|&=|\int_{s_1}^{s_2}x^{a-1}e^{-x}dx|\\
     &\leq \int_{s_3}^{\infty}x^{a-1}e^{-x}dx\\
     &=\Gamma(a,s_3).
 \end{align*}
  For good vertices $v$ the above defined $\hat{m}_i$ is by construction a lower bound of both $d_{i}(v)$ and $m_i$. From this and the above inequality we get that
  \[|\gamma\left(a,\frac{d_i(v)\Lambda_i^k}{k!}\right)-\gamma\left(a,\frac{m_i\Lambda_i^k}{k!}\right)|\leq \Gamma\left(a,\frac{\hat{m_i} \Lambda_i^k}{k!}\right).\]
  This gives us that
  \begin{equation}
    \gamma\left(a,\frac{d_i(v)\Lambda_i^k}{k!}\right)=\gamma\left(a,\frac{m_i\Lambda_i^k}{k!}\right)+O\left(\Gamma\left(a,\frac{\hat{m_i} \Lambda_i^k}{k!}\right)\right),
\end{equation}
which when using \eqref{eq_lemma3.2_1} proves \eqref{eq_lemma3.2_4} after expanding $\hat{m}_i$ around $m_i$. Noting that
\begin{equation}
    |\gamma(a,s_1)-\gamma(a,s_2)|=|\Gamma(a,s_1)-\Gamma(a,s_2)|
\end{equation}
using \eqref{eq_lemma3.2_2} proves \eqref{eq_lemma3.2_5} after expanding $d_i(v)$ around $m_i$.
For the remaining equations we use that $n_i>n/b^{kL}$ and Taylor expand $m_i$ around $m$ to get the wanted error term.
\end{proof}

And we can now proceed towards an expression for $X_r(T)$ by first considering the expectation, again restricted to a subtree $T_i$.
\begin{lemma}\label{lemma_expectation_of_subtree}
For a subtree $T_i$ rooted at $v_i$ with $d(v_i)=L$ we have
    \begin{equation}
        \begin{aligned}
                  \E\left(X_r(T_i)|T_i,\Lambda_i\right)=& O_{L^1}\left(n_i\,m_i^{-r/k-1.2}+n_i\,L\,m_i^{-r/k-1/k-1}\right)\\
       &+N_i \varphi(\Bar{a})+(\Upsilon(T_i)-N_im_i)\,m_i^{-1}\varphi(\Bar{b})\\
       & +\sum_{v\text{ good}}(d_i(v)-m_i)^2\, m_i^{-2}\varphi(\Bar{c}), 
        \end{aligned}
    \end{equation}
    for quadruples of constants $\Bar{a}$, $\Bar{b}$ and $\Bar{c}$ given in the proof below and where for a quadruple of constants $\Bar{s}=(s_1,s_2,s_3,s_4)$,
    \begin{equation}\label{def_varphi}
        \begin{aligned}
                    \varphi(\Bar{s}):=&s_1m_i^{-r/k}\Gamma(\frac{r}{k})-s_1m_i^{-r/k}\Gamma(\frac{r}{k},\frac{m_i \Lambda_i^k}{k!})\\
        &+s_2 m_i^{-r/k-1}\Gamma(\frac{r+k}{k})\\
        &+\sum_{j=1}^k s_3 m_i^{-r/k-j/k}\Gamma\left(\frac{r+j}{k}\right)\\
        &+\sum_{j=1}^k\sum_{q=j}^k s_4 m_i^{-r/k-q/k}\Gamma\left(\frac{jk+q+r}{k}\right).
        \end{aligned}
    \end{equation}
\end{lemma}
\begin{proof}
    By the linearity of the expectation
    \[\E\left(X_r(T_i)|T_i,\Lambda_i\right)=\sum_{v\in T_i}\E\left(I_{r,v}|T_i,\Lambda_i\right).\]
    Since an indicator random variable is bounded by 1 and we know that the number of bad vertices is $O_{L^1}\left(\frac{n_i}{\log^3 n_i}\right)$ we can restrict the sum to good vertices $v$ and just add the appropriate error term.
    \[\E\left(X_r(T_i)|T_i,\Lambda_i\right)=\sum_{v\text{ good}}\E\left(I_{r,v}|T_i,\Lambda_i\right)+O_{L^1}\left(\frac{n_i}{\log^3 n_i}\right).\]
    Next apply equations \eqref{eq_lemma3.2_4} and \eqref{eq_lemma3.2_5} from Lemma \ref{Lemma_incompleteGammaBoundsExpectation} to get
    \begin{equation}\label{eq_change_d_i_to_m_i}
        \begin{aligned}
                   \E\left(X_r(T_i)|T_i,\Lambda_i\right)=&O_{L^1}\left(\frac{n_i}{\log^3 n_i}\right)\\
      &+ \sum_{v\text{ good}}\Bigg[a_1 d_i(v)^{-r/k}\gamma\left(\frac{r}{k},\frac{m_i \Lambda_i^k}{k!}\right)(1+O_{L^1}(Lm_i^{-1.4}))\\
    &+a_2 d_i(v)^{-r/k-1}\gamma\left(\frac{r+k}{k},\frac{m_i \Lambda_i^k}{k!}\right)(1+O_{L^1}(Lm_i^{-1}))\\
    &+\sum_{j=1}^k a_3 d_i(v)^{-r/k-j/k}\gamma\left(\frac{r+j}{k},\frac{m_i \Lambda_i^k}{k!}\right)(1+O_{L^1}(Lm_i^{-1}))\\
    &+\sum_{j=1}^k \sum_{q=j}^k a_4 d_i(v)^{-r/k-q/k}\gamma\left(\frac{jk+q+r}{k},\frac{m_i \Lambda_i^k}{k!}\right)(1+O_{L^1}(Lm_i^{-1}))\\
    &+O\left(d_i(v)^{-\frac{1+r}{k}-1}\right)\Bigg],
        \end{aligned}
    \end{equation}
     
    for constants (depending on $r$, $k$ and possibly on the summation indices)
    \begin{equation*}
        a_1:=\frac{(k!)^{r/k}}{k\Gamma(r)},\quad a_2:=a_1, \quad a_3:=\frac{(-1)^j(k!)^\frac{j+r}{k}}{kj!\Gamma(r)},\quad a_4:=\frac{\theta(j,q)  (k!)^{\frac{jk+q+r}{k}}}{\Gamma(r) k}.
    \end{equation*}
     
    Now, each term in the sum has, for some negative number $s$, a factor $d_i(v)^{s}$. We aim to get rid of this dependence on the individual vertices by expanding this around $m_i:=\mui \log n_i$. For each such term we keep the first three terms in the expansion in order to get error terms small enough for our later purposes.
    \begin{align*}
        d_i(v)^s=&m_i^s+sm_i^{s-1}(d_i(v)-m_i)+\frac{s(s-1)}{2}m_i^{s-2}(d_i(v)-m_i)^2\\&+O(m_i^{s-3}|d_i(v)-m_i|^3).
    \end{align*}
    We have restricted ourselves to good vertices, so $|d_i(v)-m_i|\leq \log^{0.6}n_i$ and the error term is thus $O(m_i^{s-1.2})$.
  
    For readability, we let $\Bar{s}$ define a quadruple of constants $(s_1,s_2,s_3,s_4)$ and define the expression
    \begin{align*}
    \Tilde{\varphi}(\Bar{s}):=&s_1 m_i^{-r/k}\gamma\left(\frac{r}{k},\frac{m_i \Lambda_i^k}{k!}\right)+s_2 m_i^{-r/k-1}\gamma\left(\frac{r+k}{k},\frac{m_i \Lambda_i^k}{k!}\right)\\
    &+\sum_{j=1}^k s_3 m_i^{-r/k-j/k}\gamma\left(\frac{r+j}{k},\frac{m_i \Lambda_i^k}{k!}\right)\\
    &+\sum_{j=1}^k\sum_{q=j}^k s_4 m_i^{-r/k-q/k}\gamma\left(\frac{jk+q+r}{k},\frac{m_i \Lambda_i^k}{k!}\right).
\end{align*}
 
This is similar to the definition of $\varphi$ in \eqref{def_varphi}, and the main contribution of $\Tilde{\varphi}$ will be exactly $\varphi$.
Using this we can now plug in the expansion of $d_i(v)^s$ into the equation \eqref{eq_change_d_i_to_m_i} to get an expression which is readable thanks to the introduction of $\Tilde{\varphi}$. After noting that
\begin{equation}
    \begin{aligned}
            &O(m_i^{-r/k-1.2}+m_i^{-\frac{1+r}{k}-1})+O_{L^1}(Lm_i^{-r/k-1.4}+Lm_i^{-r/k-2}+Lm_i^{-r/k-1/k-1})\\
    &=O_{L^1}(m_i^{-r/k-1.2}+Lm_i^{-r/k-1/k-1}),
    \end{aligned}
\end{equation}
the expression in \eqref{eq_change_d_i_to_m_i} can be written as
    \begin{equation}
        \begin{aligned}
              O(n_im_i^{-3})+
       \sum_{v\text{ good}}&\Tilde{\varphi}(\Bar{a})+(d_i(v)-m_i)m_i^{-1}\varphi(\Bar{b})+(d_i(v)-m_i)^2m_i^{-2}\Tilde{\varphi}(\Bar{c})\\
       &+O_{L^1}(m_i^{-r/k-1.2}+Lm_i^{-r/k-1/k-1})  
        \end{aligned}
    \end{equation}
with constants (again possibly depending on the summation index)
\begin{equation*}
    b_1:=\left(-\frac{r}{k}\right)a_1,\quad b_2:=\left(-\frac{r}{k}-1\right)a_2,\quad b_3:=\left(-\frac{r}{k}-\frac{j}{k}\right)a_3,\quad b_4:= \left(-\frac{r}{k}-\frac{q}{k}\right)a_4
\end{equation*}
 
and
\begin{equation*}
c_1:=\frac{\left(-\frac{r}{k}-1\right)}{2}b_1,\quad c_2:=\frac{\left(-\frac{r}{k}-2\right)}{2}b_2,\quad c_3:=\frac{\left(-\frac{r}{k}-\frac{j}{k}-1\right)}{2}b_3,\quad c_4:=\frac{\left(-\frac{r}{k}-\frac{q}{k}-1\right)}{2}b_4.  
\end{equation*}
 
Next we let $N_i$ be the number of vertices in $T_i$. The number of good vertices in $T_i$ is then $N_i+O_{L^1}(n_i/\log^3 n_i)$ and in the error term we change from $N_i $ to $n_i$. Let $\Upsilon(T_i)$ denote the total path length of $T_i$ (again restricted to the good vertices). We can then rewrite the expression as
    \begin{equation}\label{eq_temp_2}
        \begin{aligned}
                   & O_{L^1}\left(n_i m_i^{-r/k-1.2}+L n_i m_i^{-r/k-1/k-1}\right)\\
       &+N_i \Tilde{\varphi}(\Bar{a})+(\Upsilon(T_i)-N_im_i)\,m_i^{-1}\Tilde{\varphi}(\Bar{b})\\
       & +\sum_{v\text{ good}}(d_i(v)-m_i)^2\, m_i^{-2}\Tilde{\varphi}(\Bar{c})
        \end{aligned}
    \end{equation}
We now aim to rewrite in terms of $\Gamma(\cdot,\cdot)$ instead of $\gamma(\cdot,\cdot)$. 
 Using $\gamma(a,z)=\Gamma(a)-\Gamma(a,z)$ we can rewrite $\Tilde{\varphi}(\Bar{s})$ as
        \begin{align*}
        \Tilde{\varphi}(\Bar{s})=&s_1 m_i^{-r/k}\Gamma\left(\frac{r}{k}\right)-s_1 m_i^{-r/k}\Gamma\left(\frac{r}{k},\frac{m_i\Lambda_i^k}{k!}\right)\\
        &+s_2 m_i^{-r/k-1}\Gamma\left(\frac{r+k}{k}\right)-s_2 m_i^{-r/k-1}\Gamma\left(\frac{r+k}{k},\frac{m_i \Lambda_i^k}{k!}\right)\\
        &+\sum_{j=1}^k s_3 m_i^{-r/k-j/k}\Gamma\left(\frac{r+j}{k}\right)\\
        &-\sum_{j=1}^k s_3 m_i^{-r/k-j/k}\Gamma\left(\frac{r+j}{k},\frac{m_i \Lambda_i^k}{k!}\right)\\
        &+\sum_{j=1}^k\sum_{q=j}^k s_4 m_i^{-r/k-q/k}\Gamma\left(\frac{jk+q+r}{k}\right)\\
        &-\sum_{j=1}^k\sum_{q=j}^k s_4 m_i^{-r/k-q/k}\Gamma\left(\frac{jk+q+r}{k},\frac{m_i \Lambda_i^k}{k!}\right).
    \end{align*}
    By \eqref{eq_lemma3.2_6} the fourth, sixth and eighth terms are all
    \[\Gamma\left(a,\frac{m_ix^k}{k!}\right)=O_{L^1}(Lm_i^{-1})\]
    and we can summarise this by rewriting 
    \begin{align*}
        \varphi(\Bar{s})=&s_1m_i^{-r/k}\Gamma\left(\frac{r}{k}\right)-s_1m_i^{-r/k}\Gamma\left(\frac{r}{k},\frac{m_i \Lambda_i^k}{k!}\right)\\
        &+s_2 m_i^{-r/k-1}\Gamma\left(\frac{r+k}{k}\right)\\
        &+\sum_{j=1}^k s_3 m_i^{-r/k-j/k}\Gamma\left(\frac{r+j}{k}\right)\\
        &+\sum_{j=1}^k\sum_{q=j}^k s_4 m_i^{-r/k-q/k}\Gamma\left(\frac{jk+q+r}{k}\right)+O_{L^1}(Lm_i^{-r/k-1/k-1}).
    \end{align*}
    The only remaining part now is getting rid of the error part of $\Tilde{\varphi}$. In particular, in \eqref{eq_temp_2}, the terms
    \begin{align*}
      &  \sum_{v\text{ good}}(d_i(v)-m_i)^2 m_i^{-2}O_{L^1}(Lm_i^{-r/k-1/k-1}),\\
      &(\Upsilon(T_i)-N_im_i)m_i^{-1}O_{L^1}(Lm_i^{-r/k-1/k-1}),\\
      &N_i O_{L^1}(Lm_i^{-r/k-1/k-1})
    \end{align*} are all $O_{L^1}(n_i Lm_i^{-r/k-1/k-1})$.
    The remaining terms of $\Tilde{\varphi}(\Bar{s})$ are now exactly those in the definition of $\varphi(\Bar{s})$. This is what we set out to prove and so this finishes the proof of the lemma.

\end{proof}

Our next step is handling the variance. When finding the expectation of the indicators of individual vertices being $r$-records the structure of the tree did not matter, only the depth of the vertex (since it is only dependent on the vertices on the path from the root). For the pairwise covariances of these indicators the same intuition holds, the shape of the tree does not matter, only the vertices on the paths from the root to the corresponding vertices come into play.

\begin{lemma}\label{lemma_variance}
For a subtree $T_i$ rooted at $v_i$ with $d(v_i)=L$ we have
    \begin{equation}
        \E\left(\Var\left(X_r(T_i)|T_i,\Lambda_i\right)|n_i\right)=O\left(n_i^2 m_i^{-\frac{2r+1}{k}}\right).
    \end{equation}
\end{lemma}
\begin{proof}
    Let $v$ and $w$ be a pair of vertices in $T_i$ with last common ancestor $u$. Let these have depths (in the subtree) $d_i(v)=s$,  $d_i(w)=t$ and $d_i(u)=l$.
    We say that a pair $(v,w)$ is good if both vertices are good and $l\leq \frac{m_i}{3}$, and bad if not. We consider the indicator random variables $I_{r,v}$ and $I_{r,w}$ from before and note that these are independent when conditioned on $Z=\min_{1\leq j\leq l} Y_{k,u_j}$ where the $u_j$'s are the vertices on the path from the root to $u$. By this independence and Corollary \ref{corollary_expectation_indicator_leading_term}
    \begin{equation}
        \E\left(I_{r,v}I_{r,w}|T_i,\Lambda_i,Z=z\right)=\psi^*(s-l,z\wedge \Lambda_i)\psi^*(t-l,z\wedge \Lambda_i)+O\left(m_i^{-\frac{2r+1}{k}}\right),
    \end{equation}
    where $a\wedge b:=\min\{a,b\} $. The function $\psi^*$ is increasing in its second argument and so we get the bound (which is independent of $Z$)
    \begin{equation}
        \E\left(I_{r,v}I_{r,w}|T_i,\Lambda_i\right)\leq\psi^*(s-l,\Lambda_i)\psi^*(t-l, \Lambda_i)+O\left(m_i^{-\frac{2r+1}{k}}\right).
    \end{equation}
    The conditional covariance of the indicators for a good pair $(v,w)$ is then bounded by
    \begin{equation}\label{eq_temp_10}
        \begin{aligned}
                 & \Cov\left(I_{r,v},I_{r,w}|T_i,\Lambda_i\right)\\
       &=\E\left(I_{r,v}I_{r,w}|T_i,\Lambda_i\right)-\E\left(I_{r,v}|T_i,\Lambda_i\right)\E\left(I_{r,w}|T_i,\Lambda_i\right)\\
        &\leq \psi^*(s-l,\Lambda_i)\psi^*(t-l, \Lambda_i)-\psi^*(s,\Lambda_i)\psi^*(t, \Lambda_i)+O\left(m_i^{-\frac{2r+1}{k}}\right)\\
        &=O\left(m_i^{-\frac{2r+1}{k}}+lm_i^{-1-\frac{2r}{k}}\right)  
        \end{aligned}
    \end{equation}
    where the last statement follows from the complete binary tree case \cite[eq (3.26)-(3.29)]{Cai2018CuttingRN_kcut_CaiHolmgren}. The estimate from the binary tree case applies since the expectation of the indicator $I_{r,v}$ is independent from the tree structure, it only depends on the depth of the vertex $v$. Similarly the covariance only depends on what happens on the path between the vertices $v$ and $w$, but this path is also independent of the split tree structure. What does change from the complete binary tree case is the number of pairs of vertices. 
    We now consider the sum of covariances of good pairs $(v,w)$. We proceed as in~\cite[eq. (34)]{1cut_Holmgren_arxiv}. Recall that $\mathcal{G}_j$ is the $\sigma$-field generated by the split vectors of vertices up to level $j$. Let $n_{iu}$ be the number of balls in the subtree rooted at $u$, with $d_i(u)=l$, then by conditioning on the split vectors we have the stochastic bound (see~\cite{1cutHolmgren} for details)
    \[\E(n_{iu}|\mathcal{G}_{L+l},n_i)\leq n_i \prod_{j=1}^l W_j+ s_1 l\]
    By this,
    \[\E(n_{iu}|n_i)\leq n_i \prod_{j=1}^l \E(W_j)+s_1 l=\frac{n_i}{b^l}+s_1l.\]
    Similarly, 
     \[\E(n^2_{iu}|\mathcal{G}_{L+l},n_i)\leq n^2_i \prod_{j=1}^l W^2_j+O\left(n_i l\prod_{j=1}^l W_j\right)+O(l^2)\]
    And so, using this and $\E(W^2_j)\leq \E(W_j)=\frac{1}{b}$ we get
    \[\E(n^2_{iu}|n_i)\leq n^2_i \prod_{j=1}^l \E(W^2_j)+O\left(\frac{n_i l}{b^l}\right)+O(l^2)\leq \frac{n_i^2}{(b+\epsilon)^l}+O\left(\frac{n_i l}{b^l}+l^2\right)\]
    for some $\epsilon>0$.
    We then have, by combining this with~\eqref{eq_temp_10},
    \begin{equation}
    \begin{aligned}
           \sum_{(v,w)\text{ good}}\Cov\left(I_{r,v},I_{r,w}|T_i,\Lambda_i\right)&=O_{L^1}\left(\sum_{l} b^l \frac{n_i^2}{(b+\epsilon)^l}\left( m_i^{-\frac{2r+1}{k}}+lm_i^{-1-\frac{2r}{k}}\right)\right)\\
           &=O_{L^1}\left(n_i^2 m_i^{-\frac{2r+1}{k}}\right).
           \end{aligned}
    \end{equation}
  We now need to handle the bad pairs. First we calculate a bound on the number of pairs such that both vertices themselves are good, but $l>\frac{m_i}{3}$. For this purpose, let $l_0=\lfloor \frac{m_i}{3}\rfloor+1$. By the above calculation the expectation of the squared number of balls in a subtree rooted at $l_0$ is 
  \[O\left(\frac{n_i^2}{(b+\epsilon)^{l_0}}+\frac{n_i l_0}{b^{l_0}}+l_0^2\right).\]
  When summing this over the vertices at level $l_0$ it is convenient to bound the number of vertices at level $l_0$ differently for the three error terms. For the first two, $b^{l_0}$ suffices. For the third, using $N_i=O_{L^1}(n_i)$ is more convenient. In total this is
  \[O_{L^1}\left(b^{l_0 }\frac{n_i^2}{(b+\epsilon)^{l_0}}+b^{l_0}\frac{n_i l_0}{b^{l_0}}+n_i l_0^2\right)=O_{L^1}(n_i^2 m_i^{-\frac{2r+1}{k}})\]
  which is then a bound on the number of bad pairs where both vertices are good.   
    The number of bad vertices is $O_{L^1}(n_i m_i^{-\delta})$ for any $\delta>0$, and so the number of bad pairs where at least one vertex is itself bad is $O_{L^1}(n_i^2 m_i^{-\delta})$. The covariance is bounded by 1, and so the contribution of the bad pairs is
    \begin{equation}
        \sum_{(v,w)\text{ bad}}\Cov\left(I_{r,v},I_{r,w}|T_i,\Lambda_i\right)=O_{L^1}\left(n_i^2 m_i^{-\frac{2r+1}{k}}\right).
    \end{equation}
\end{proof}

\begin{lemma}\label{lemma_can_write_as_sum_of_expectations}
Let $T_i$ for $i\in \{1,\ldots,b^L\}$ be the subtrees of $T$ with roots at depth $L$, then
\begin{equation}
    X_r(T)=\sum_{i=1}^{b^L} \E\left(X_r(T_i)|T_i,\Lambda_i\right)+o_p(n m^{-r/k-1}).
\end{equation}
\end{lemma}
\begin{proof}
    The proof follows the same structure as in \cite[Lemma 2.3]{1cutHolmgren} and \cite[Lemma 2.3]{HOLMGREN_2010_RandomrecordsAndCuttingsInBinarySearchTrees_18}. Let $\mathcal{F}_L$ be the $\sigma$-field generated by $\{\lambda_v,d(v)\leq L\}$ and $\mathcal{F}^*_L$ the $\sigma$-field generated by $T$ and $\mathcal{F}_L$. The number of records in the entire tree $T$ can be written as $X_r(T)=P^*+\sum_{i=1}^{b^L} X_r(T_i)$ where the $T_i:=T_{v_i}$ are the subtrees rooted at vertices at level $L$ and $P^*$ is the number of $r$-records among the vertices at a lower depth than $L$. Conditioning on $\mathcal{F}^*_L$ the $X_r(T_i)$ are independent and $E(X_r(T_i)|\mathcal{F}^*_L)= \E\left(X_r(T_i)|T_i,\Lambda_i\right)$. Now,

    \begin{equation}
        \begin{aligned}
                   & \E\left(\left(X_r(T)-P^*-\sum_{i=1}^{b^L} \E\left(X_r(T_i)|T_i,\Lambda_i\right)\right)^2 \Bigg|\mathcal{F}^*_L\right)\\
        &=   \E\left(\left(\sum_{i=1}^{b^L}X_r(T_i)-\E\left(X_r(T_i)|T_i,\Lambda_i\right)\right)^2 \Bigg|\mathcal{F}^*_L\right)\\
        &=\sum_{i=1}^{b^L} \E\left(\bigg(X_r(T_i)-\E\left(X_r(T_i)|T_i,\Lambda_i\right)\bigg)^2 \Bigg|\mathcal{F}^*_L\right)\\
        &=\sum_{i=1}^{b^L}\Var\left(X_r(T_i)|T_i,\Lambda_i\right)
        \end{aligned}
    \end{equation}
    Taking the expectation of the conditional expectation above gives
 
\begin{equation}\label{eq_temp_8}
                 \E\left(\left(X_r(T)-P^*-\sum_{i=1}^{b^L} \E\left(X_r(T_i)|T_i,\Lambda_i\right)\right)^2 \right)=\sum_{i=1}^{b^L}\E \left[\Var\left(X_r(T_i)|T_i,\Lambda_i\right)\right].
\end{equation}
    Combining \eqref{eq_bound_n_i} with Lemma \ref{lemma_variance} shows that
    \begin{equation}\label{eq_temp_7}
        \sum_{i=1}^{b^L}\E \left[\Var\left(X_r(T_i)|T_i,\Lambda_i\right)|n_i\right]=O\left(\sum_{i=1}^{b^L} n_i^2 m^{-\frac{2r+1}{k}}\right).
    \end{equation}
    Now the expected value of \eqref{eq_temp_7} is equal to the expected value of \eqref{eq_temp_8}. By \cite[Equation (2.17)]{1cutHolmgren} $\sum_{i=1}^{b^L}\E(n_i^2)=o(n^2/\log^s n)$ for arbitrarily large $s$ and so \eqref{eq_temp_8} is $o(n^2 m^{-\frac{2r+1}{k}-1})$. An application of the Markov inequality finishes the lemma.
\end{proof}

It is now time to write this as a triangular array, which we construct as the main lemma of this section.
\begin{lemma}\label{lemma_main_lemma_triangular_array}
After a suitable rescaling $X_r(T)$ can be written as a sum of random variables as
    \[\frac{m^{\frac{r}{k}+1}}{\alpha a_1 n}\left(X_r(T)-f_{n,r,k}\right)=-\sum_{d(v)\leq L} \xi_v - \sum_{j=1}^n \xi'_j+o_p(1).\]
    where $f_{n,r,k}$ is deterministic and $\xi_v$ and $\xi'_j$ are random variables, all of which are defined later.
\end{lemma}
The proof will involve our derived expression for the expectation for a subtree in Lemma \ref{lemma_expectation_of_subtree} in combination with Lemma \ref{lemma_can_write_as_sum_of_expectations}. In the resulting expression we will get different types of terms that we handle with the following six lemmas, the proofs of which are placed after the proof of Lemma \ref{lemma_main_lemma_triangular_array}.
\begin{lemma}\textbf{Type 1.}\label{Type_1_Lemma}
    For $c\in \{-\frac{r}{k},-\frac{r}{k}-1,-\frac{r}{k}-\frac{j}{k}\}$ and $j\in [k]$, we have
 \[\sum_{i=1}^{b^L}N_im_i^c=\sum_{d(v)=L}\alpha n_v m_v^c +o_p(nm^{c-1}).\] 
\end{lemma}
\begin{lemma}\textbf{Type 2.}\label{Type_2_Lemma}
We can rewrite
    \[\sum_{i=1}^{b^L}N_im_i^{-r/k}\Gamma\left(\frac{r}{k},\frac{m_i\Lambda_i^k}{k!}\right)=\sum_{d(v)\leq L}\alpha n_v m^{-r/k}\Gamma\left(\frac{r}{k},\frac{mY_v^k}{k!}\right)+o_p(nm^{-r/k-1}).\]
\end{lemma}
\begin{lemma}\textbf{Type 3.}\label{Type_3_Lemma}
Let $\zeta$ be the constant from \eqref{eq_expectation_path_length}. Then
        \begin{equation*}
        \sum_{i=1}^{b^L}\frac{\Upsilon(T_i)}{m_i^2}m_i^c=\sum_{i=1}^{b^L}\alpha n_i m_i^{c-1}+\zeta nm^{c-2}+o_p(nm^{-r/k-1})
    \end{equation*}
    for $c\in\{-\frac{r}{k}+1,-\frac{r}{k},-\frac{r}{k}-\frac{j}{k}+1\} $ and $j\in [k]$. 
    From this the contribution of a term of type 3 (defined below) is
    \[\zeta nm^{c-2}+o_p(nm^{-r/k-1}).\]
\end{lemma}
\begin{lemma}\textbf{Type 4.}\label{Type_4_Lemma}
We have
    \begin{equation*}
        \sum_{i=1}^{b^L}(\Upsilon(T_i)-N_im_i)m_i^{-r/k-1}\Gamma\left(\frac{r}{k},\frac{m_i\Lambda_i^k}{k!}\right)=O_{L^1}(Lnm^{-r/k-2})=o_p(nm^{-r/k-1})
    \end{equation*}
    and so when rescaling to get the triangular arrays the contribution from these terms vanishes.
\end{lemma}
\begin{lemma}\textbf{Type 5.}\label{Type_5_Lemma}
We have
        \begin{equation*}
        \sum_{i=1}^{b^L}\frac{\sum_{v\,\mathrm{ good}}(d_i(v)-m_i)^2}{m_i^3}m_i^c=\mu^{-2}\sigma^2\alpha n m^{c-2}+o_p(nm^{-r/k-1})
    \end{equation*}
     for $c\in\{-\frac{r}{k}+1,-\frac{r}{k},-\frac{r}{k}-\frac{j}{k}+1\} $ and $j\in [k]$.
\end{lemma}
\begin{lemma}\textbf{Type 6.}\label{Type_6_Lemma}
               We have
               \begin{equation*}
        \sum_{i=1}^{b^L}(\sum_{v\,\mathrm{good}}(d_i(v)-m_i)^2)m_i^{-r/k-2}\Gamma\left(\frac{r}{k},\frac{m_i\Lambda_i^k}{k!}\right)=O_{L^1}(Lnm^{-r/k-2})=o_p(n m^{-r/k-1})
    \end{equation*}
        and so when rescaling to get the triangular arrays the contribution from these terms vanishes.
\end{lemma}
We now construct the triangular array and prove Lemma \ref{lemma_main_lemma_triangular_array}.
\begin{proof}[Proof of Lemma \ref{lemma_main_lemma_triangular_array}]
    In the new expression for $X_r(T)$ obtained from combining Lemma \ref{lemma_expectation_of_subtree} and Lemma \ref{lemma_can_write_as_sum_of_expectations}
\begin{equation}\label{eq_temp_22}
    \begin{aligned}
            \sum_{i=1}^{b^L}\Bigg[&N_i\varphi(\Bar{a})+(\Upsilon(T_i)-N_im_i)\,m_i^{-1}\varphi(\Bar{b})\\
    &+\sum_{v\text{ good}}(d_i(v)-m_i)^2\, m_i^{-2}\varphi(\Bar{c})+O_{L^1}\left(n_i m_i^{-r/k-1.2}+L n_i m_i^{-r/k-1/k-1}\right)\Bigg]\\
    &+o_p(n m^{-r/k-1})
    \end{aligned}
\end{equation}
we aim to expand this expression over all occurrences of $\varphi(\cdot)$ and collect terms. The terms will be handled according to their type, of which there are six. These are defined as follows:
\begin{enumerate}
    \item \begin{equation*}
        \sum_{i=1}^{b^L}N_im_i^c,\quad\text{for }c\in \{-\frac{r}{k},-\frac{r}{k}-1,-\frac{r}{k}-\frac{j}{k}\}\text{ and }j\in [k],
    \end{equation*} 
    \item \begin{equation*}
        \sum_{i=1}^{b^L}N_im_i^{-r/k}\Gamma\left(\frac{r}{k},\frac{m_i\Lambda_i^k}{k!}\right),
    \end{equation*}
    \item \begin{equation*}
        \sum_{i=1}^{b^L}(\Upsilon(T_i)-N_im_i)m_i^c,\quad\text{for }c\in \{-\frac{r}{k}-1,-\frac{r}{k}-2,-\frac{r}{k}-\frac{j}{k}-1\}\text{ and }j\in [k],
    \end{equation*} 
        \item \begin{equation*}
        \sum_{i=1}^{b^L}(\Upsilon(T_i)-N_im_i)m_i^{-r/k-1}\Gamma\left(\frac{r}{k},\frac{m_i\Lambda_i^k}{k!}\right),
    \end{equation*}

    \item \begin{equation*}
        \sum_{i=1}^{b^L}(\sum_{v\text{ good}}(d_i(v)-m_i)^2)m_i^c,\quad\text{for }c\in \{-\frac{r}{k}-2,-\frac{r}{k}-3,-\frac{r}{k}-\frac{j}{k}-2\}\text{ and }j\in [k],
    \end{equation*} 
            \item \begin{equation*}
        \sum_{i=1}^{b^L}(\sum_{v\text{ good}}(d_i(v)-m_i)^2)m_i^{-r/k-2}\Gamma\left(\frac{r}{k},\frac{m_i\Lambda_i^k}{k!}\right).
    \end{equation*}

\end{enumerate}
The plan for all terms of each of these types is:
\begin{enumerate}
    \item Keep as it is and it will be part of $\{\xi'_j\}$, random variables in the triangular array.
    \item Get rid of some of the randomness by changing from $m_i$ to $m$ and $N_i$ to $\alpha n_v$ and controlling the resulting error terms. This will form $\{\xi_v\}$, random variables that form the triangular array.
    \item Use existing results for the total path length to transform the terms into a deterministic factor.
    \item Find a probabilistic bound of the terms whose contribution vanish after rescaling.
    \item Adjust existing results from the 1-cut case \cite{1cutHolmgren} to transform the main contribution of the terms into a deterministic factor, with the random contributions vanishing after rescaling.
    \item Find a probabilistic bound of the terms whose contribution vanish after rescaling.
\end{enumerate}
We will apply Lemmas~\ref{Type_1_Lemma}--\ref{Type_6_Lemma} to handle these terms.

We start with terms of type 1. The only terms that only consist of a constant times $ \sum_{i=1}^{b^L}N_im_i^c$ for some constant $c$, are the ones that come from expanding $\varphi(\Bar{a})$. We handle each of these individually using Lemma~\ref{Type_1_Lemma} and collect the non-error term contributions. We then get, after some bookkeeping, 

\begin{equation}\label{eq_type1}
\begin{aligned}
    \sum_{d(v)=L}\alpha n_v m_v^{-r/k}\Bigg( & a_1 \Gammark+a_2\Gammarkp m_v^{-1}+\sum_{j=1}^k a_3 \Gamma\left(\frac{r+j}{k}\right)m_v^{-j/k}\\
    &+\sum_{j=1}^k\sum_{q=j}^k a_4\Gamma\left(\frac{jk+q+r}{k}\right)m_v^{-q/k}\Bigg).
    \end{aligned}
\end{equation}
We proceed similarly for the other types.
From terms of type 2 we get by Lemma~\ref{Type_2_Lemma} the main contribution
\begin{equation}\label{eq_type2}
    \sum_{d(v)\leq L}a_1 \alpha n_v m^{-r/k}\Gamma\left(\frac{r}{k},\frac{mY_v^k}{k!}\right).
\end{equation}
We continue the bookkeeping for terms of type 3 and get the main contribution, by Lemma~\ref{Type_3_Lemma}:
\begin{equation}\label{eq_type3}
\begin{aligned}
    \zeta nm^{-r/k-1}\Bigg(& b_1 \Gammark+b_2\Gammarkp m^{-1}+\sum_{j=1}^k b_3 \Gamma\left(\frac{r+j}{k}\right)m^{-j/k}\\
    &+\sum_{j=1}^k\sum_{q=j}^k b_4\Gamma\left(\frac{jk+q+r}{k}\right)m^{-q/k}\Bigg).
    \end{aligned}
\end{equation}
 
The main contribution of terms of type 5 is, by Lemma~\ref{Type_5_Lemma}:
\begin{equation}\label{eq_type5}
\begin{aligned}
           \mu^{-2} \sigma^2\alpha nm^{-r/k-1}\Bigg(& c_1 \Gammark+c_2\Gammarkp m^{-1}
           +\sum_{j=1}^k c_3 \Gamma\left(\frac{r+j}{k}\right)m^{-j/k}\\&+\sum_{j=1}^k\sum_{q=j}^k c_4\Gamma\left(\frac{jk+q+r}{k}\right)m^{-q/k}\Bigg).
\end{aligned}
\end{equation}
 
Terms of type 4 and type 6 are handled by Lemma~\ref{Type_4_Lemma} and Lemma~\ref{Type_6_Lemma} respectively and their contribution vanishes.
For notational purposes we define, in a similar fashion to the definition of $\varphi,$ for a quadruple $(s_1,\,s_2\,,s_3,\,s_4)$ 
\begin{equation}
\begin{aligned}
    \varphi'(\Bar{s}):=&s_1\Gammark+s_2\Gammarkp m^{-1}+\sum_{j=1}^k s_3\Gamma\left(\frac{r+j}{k}\right)m^{-j/k}\\
    &+\sum_{j=1}^k\sum_{q=j}^k s_4\Gamma\left(\frac{jk+q+r}{k}\right)m^{-q/k}.
\end{aligned}
\end{equation}
 
With the aim to rescale $X_r(T)$ to get sums of random variables, remember that $Y_{k,v}$ are i.i.d. Gamma($k,1$) and define random variables $\xi_v$ using the terms of type 2 (from \eqref{eq_type2}) as
\[\xi_v:=\frac{mn_v}{n}\Gamma\left(\frac{r}{k},\frac{mY^k_{k,v}}{k!}\right).\]
These will be the main object of the next section. For the convergence later we need to make some seemingly arbitrary adjustments by subtracting things from both sides of the expressions. For this purpose (and for notational purposes later) we define the deterministic terms
\begin{equation}
\label{eq_D1_def}
    D_1:= m \left(d_1+d_2 m^{-1}+\sum_{j=1}^k d_3 m^{-j/k}+\sum_{j=1}^k\sum_{q=j}^k d_4 m^{-q/k}\right)=m \varphi'(\Bar{d}).
\end{equation}
 
for constants
\begin{equation}\label{eq_d_const_def}
\begin{aligned}
        &d_1:=\Gammark,\quad & d_2:=\frac{a_2}{a_1}\,\Gammarkp,\\
        &d_3:=\frac{a_3}{a_1}\,\Gamma\left(\frac{r+j}{k}\right),\quad & d_4:=\frac{a_4}{a_1}\,\Gamma\left(\frac{jk+q+r}{k}\right).
\end{aligned}
\end{equation}
 
Using this as a part, define
\begin{equation}
    D':= \Gammarkp\left( - \mui \log\log n\right)-D_1.
\end{equation}
The contributions from terms of type 3 and type 5 in \eqref{eq_type3} and \eqref{eq_type5} are both deterministic and will form a deterministic correction term. We combine this with a rescaled copy of $D'$ and get the deterministic centering term

\begin{equation}
\left(\zeta \varphi'(\Bar{b})+\mu^{-2}\alpha\sigma^2\varphi'(\Bar{c})\right)nm^{-r/k-1}-\frac{\alpha a_1 n}{m^{\frac{r}{k}+1}}D'.
\end{equation}
As this is used as a centering term we only need to keep terms of order at least $\frac{n}{m^{r/k+1}}$ as the lower order terms will vanish in the rescaling. We define
    \begin{equation}\label{eq_fnrk_def}
            f_{n,r,k}:= nm^{-r/k-1}\left(\zeta b_1\Gammark+\mu^{-2}\alpha\sigma^2c_1\Gammark-\alpha a_1 D'\right)
    \end{equation}

The contribution from terms of type 1 is still random, but only dependent on the subtree sizes. We rescale \eqref{eq_type1} and define
\begin{equation}\label{eq_D_def}
    D:=\frac{m^{\frac{r}{k}+1}}{ n}\left(\sum_{d(v)=L}  n_v m_v^{-r/k}(d_1+d_2 m_v^{-1}+\sum_{j=1}^k d_3 m_v^{-j/k}+\sum_{j=1}^k\sum_{q=j}^k d_4 m_v^{-q/k})\right).
\end{equation}

Using this we define a second set of random variables
\[\xi'_j=-\frac{D}{n}-\frac{D'}{n}\]
which when rescaling $X_r(T)$ can be used to get
\[\frac{m^{\frac{r}{k}+1}}{\alpha a_1 n}\left(X_r(T)-f_{n,r,k}\right)=-\sum_{d(v)\leq L} \xi_v - \sum_{j=1}^n \xi'_j+o_p(1).\]
\end{proof}

\subsection{Type 1-6 proofs}
\begin{proof}[Proof of Lemma \ref{Type_1_Lemma} (Type 1)]
    Recall the variance result $\Var(N)=o(n^2)$ from the introduction which together with \cite[Equation (2.17)]{1cutHolmgren} give that $\sum_{i=1}^{b^L}\E(n^2_i)=o\left(\frac{n^2}{\log^\delta n}\right)$ for any $\delta>0$ by choosing $\beta$ large enough. This gives that
    \begin{equation*}
        \begin{aligned}
            \E\left(\Var \left(\sum_{i=1}^{b^L} N_im_i^c|\Omega_L\right)\right)&=\E\left(o\left(m^{2c}\sum_{i=1}^{b^L}n^2_i\right)\right)=o\left(n^2 m^{2c-2}\right)
        \end{aligned}
    \end{equation*}
    and using Assumption \ref{assumption2} we get
    \[\sum_{i=1}^{b^L}\E(N_im_i^c|\Omega_L)-\sum_{i=1}^{b^L}\alpha n_i m_i^c=O\left(nm^{c-1-\epsilon}\right).\]
   Applying Chebyshev's inequality then gives the wanted statement after changing the notation from $n_i$ to $n_v$, and consequently the summation from $1\leq i \leq b^L$ to $d(v)=L$.
\end{proof}
\begin{proof}[Proof of Lemma \ref{Type_2_Lemma} (Type 2)]
    Using Lemma \ref{Type_1_Lemma} and that the incomplete gamma function is $O(1)$ since it is by construction bounded by the gamma function (see Appendix~\ref{appendix}) we get
    \[\sum_{i=1}^{b^L}N_i m_i^{-r/k}\Gamma\left(\frac{r}{k},\frac{m_i \Lambda_i^k}{k!}\right)=\sum_{i=1}^{b^L}\alpha n_i m_i^{-r/k}\Gamma\left(\frac{r}{k},\frac{m_i \Lambda_i^k}{k!}\right)+o_p(nm^{-r/k-1}).\]
    Now by Lemma \ref{Lemma_incompleteGammaBoundsExpectation} we have
    \[m_i^{-r/k}\Gamma\left(\frac{r}{k},\frac{m_i \Lambda_i^k}{k!}\right)-m^{-r/k}\Gamma\left(\frac{r}{k},\frac{m \Lambda_i^k}{k!}\right)=O_{L^1}(m^{-r/k-2}L^2)\]
    and so
    \begin{align}
        &\sum_{i=1}^{b^L}\alpha n_i m_i^{-r/k}\Gamma\left(\frac{r}{k},\frac{m_i \Lambda_i^k}{k!}\right)+o_p(nm^{-r/k-1})\\
        &= \sum_{i=1}^{b^L}\alpha n_i m^{-r/k}\Gamma\left(\frac{r}{k},\frac{m \Lambda_i^k}{k!}\right)+o_p(nm^{-r/k-1})+O_{L^1}(n m^{-r/k-2}L^2)\\
        &=\sum_{i=1}^{b^L}\alpha n_i m^{-r/k}\Gamma\left(\frac{r}{k},\frac{m \Lambda_i^k}{k!}\right)+o_p(nm^{-r/k-1}). \label{localLabel_1}
    \end{align}
    \color{black}
Now we proceed to handle $\Lambda_i$ in this expression. Recall that $\Lambda_i$ is the minimum of $L+1$ independent Gamma($k,1$) random variables. Let $\Lambda_{i_j}$ denote the $j$-th minimum, so that $\Lambda_{i_1}=\Lambda_i$. When $P(v_i)$ is the path from the root $r$ to $v_i$ these are $Y_v:v\in P(v_i)$. Let $a=(2k!\log(m)/m)^{1/k}$. The probability that at least $\lfloor\beta\rfloor+1$ of the $L+1$ random variables $Y_v$ are less than a is then, by a union bound at most
\begin{equation*}
    \binom{L+1}{\lfloor\beta\rfloor+1}\P(\text{Gamma}(k,1)\leq a)^{\lfloor\beta\rfloor+1}.
\end{equation*}
Using the expansion $\P(\text{Gamma}(k,1)\leq a)=1-Q(k,a)=\frac{a^k}{k!}+O(a^{k+1})$ a union bound over all $b^L$ such paths gives that the probability that this happens for some $i$ is $O\left(b^L(2Lm^{-1}\log m)^{\lfloor\beta\rfloor+1}\right)$, which is $o(1)$.
The probability that there are at most $\lfloor\beta\rfloor$ of the $Y_v$ that are less than $a$ on all paths to level $L$ goes to 1 and so, by the inequality \eqref{eq_Gamma_ineq}, when this happens we have
    \begin{equation}
        0\leq \sum_{v\in P(v_i)}\Gamma\left(\frac{r}{k},\frac{mY_v^k}{k!}\right)-\sum_{j=1}^{\lfloor\beta\rfloor}\Gamma\left(\frac{r}{k},\frac{m \Lambda_{i_j}^k}{k!}\right)\leq L\Gamma\left(\frac{r}{k},\frac{m a^k}{k!}\right)=O(m^{-2}L).
    \end{equation}
    Then, again given this is true,
        \begin{align}
        \sum_{i=1}^{b^L}n_i \sum_{j=1}^{\lfloor\beta\rfloor}\Gamma\left(\frac{r}{k},\frac{m \Lambda_{i_j}^k}{k!}\right)&=\sum_{i=1}^{b^L}n_i \sum_{v\in P(v_i)}\Gamma\left(\frac{r}{k},\frac{m Y_v^k}{k!}\right)+O(nm^{-2}L)\nonumber\\
        &=\sum_{d(v)\leq L}\Gamma\left(\frac{r}{k},\frac{m Y_v^k}{k!}\right)\sum_{i:v\in P(v_i)} n_i +O(nm^{-2}L)\nonumber\\
        &=\sum_{d(v)\leq L}\Gamma\left(\frac{r}{k},\frac{m Y_v^k}{k!}\right) n_v +O(nm^{-2}L),\label{localLabel2}
    \end{align}
    where the last step uses that $n_v-s_0 b^L\leq \sum_{i:v\in P(v_i)}n_i\leq n_v$. Now the second smallest value $\Lambda_{i_2}$ is at most $x$ if at least two of the $Y_v$ are less than $x$. So $\P(\Lambda_{i_2}\leq x)$ equals
    \begin{equation}
        \begin{aligned}
            &1-\P(\text{Gamma}(k,1)>x)^{L+1}-(L+1)\P(\text{Gamma}(k,1)>x)^{L}\P(\text{Gamma}(k,1)\leq x)\\
        &=1-Q(k,x)^{L+1}-(L+1)Q(k,x)^L(1-Q(k,x))\\
        &=O(x^{2k}L^2)
        \end{aligned}
    \end{equation}
    where the last step uses the expansion~\cite[8.7.3]{NIST} of $Q(k,x)$. With this we can calculate the expectation of $\Gamma\left(\frac{r}{k},\frac{m \Lambda_{i_j}^k}{k!}\right)$ by integrating by parts and using the derivative of the incomplete gamma function \cite[8.8.13]{NIST},
    \begin{equation}
        \begin{aligned}
            \E\left(\Gamma\left(\frac{r}{k},\frac{m \Lambda_{i_j}^k}{k!}\right)\right)&=-\int_0^\infty \frac{d}{dx}\left(\Gamma\left(\frac{r}{k},\frac{m x^k}{k!}\right)\right)O(x^{2k}L^2)\,dx\\
            &=O\left(L^2 m^{r/k}\right)\int_0^\infty x^{2k+r-1}e^{-\frac{m}{k!}x^k}\,dx\\
            &=O\left(L^2 m^{-2}\right)
        \end{aligned}
    \end{equation}
   implying that $ \sum_{i=1}^{b^L}n_i \sum_{j=2}^{\lfloor\beta\rfloor}\Gamma\left(\frac{r}{k},\frac{m \Lambda_{i_j}^k}{k!}\right)=O_{L^1}\left(nL^2m^{-2}\right)$ since $\Lambda_{i_j}\geq \Lambda_{i_2}$ implies $\Gamma\left(\frac{r}{k},\frac{m \Lambda_{i_j}^k}{k!}\right)\leq \Gamma\left(\frac{r}{k},\frac{m \Lambda_{i_2}^k}{k!}\right)$ for $j>2$. The Markov inequality and combining \eqref{localLabel_1} and \eqref{localLabel2} provides the final steps of proving the lemma and the term(s) of type 2 can now be written in the form that we will turn into a triangular array.
\end{proof}
\begin{proof}[Proof of Lemma \ref{Type_3_Lemma} (Type 3)]
    This follows the proof of \cite[Lemma 1.1]{1cutHolmgren} improving the result slightly by keeping some extra precision in the error terms. From this previous proof we get (after just noticing that $m_i$ is deterministic when conditioning on $\Omega_L$)
    \[\E\left(\sum_{i=1}^{b^L}\frac{\Upsilon(T_i)}{m_i^2}m_i^c|\Omega_L\right)=\sum_{i=1}^{b^L}\frac{\alpha n_i}{m_i}m_i^c+\sum_{i=1}^{b^L}\frac{n_ir(n_i)}{m_i^2}m_i^c\]
    and
    \[\sum_{i=1}^{b^L}\Var(\Upsilon(T_i)|\Omega_L)\leq \sum_{i=1}^{b^L} O(n_i^2m_i^2).\]
Continuing,
\begin{align*}
    \E\left(\Var\left(\sum_{i=1}^{b^L}\frac{\Upsilon(T_i)}{m_i^2}m_i^c|\Omega_L\right)\right)&=  \E\left(\sum_{i=1}^{b^L}\Var(\Upsilon(T_i)|\Omega_L)m_i^{2c-4}\right)\\
    &\leq\E\left(\sum_{i=1}^{b^L}O(n_i^2m_i^2)m_i^{2c-4}\right)\\
    &=O\left(\sum_{i=1}^{b^L}\E(n_i^2m_i^{2c-2})\right)\\
    &=O\left(\sum_{i=1}^{b^L}\E(n_i^2)\right)
\end{align*}
since $c\leq 1$. By \cite[Equation (2.17)]{1cutHolmgren}, $\sum_{i=1}^{b^L}\E(n_i^2)=o\left(\frac{n^2}{\log^\delta n}\right)$ holds for any $\delta>0$ by choosing $\beta$ large enough and so
\begin{align*}
    O\left(\sum_{i=1}^{b^L}\E(n_i^2)\right)=o(n^2m^{-8}).
\end{align*}

Using Chebyshev's inequality we get
\begin{equation*}
    \sum_{i=1}^{b^L}\frac{\Upsilon(T_i)}{m_i^2}m_i^c=\sum_{i=1}^{b^L}\frac{\alpha n_i}{m_i}m_i^c+\sum_{i=1}^{b^L}\frac{n_ir(n_i)}{m_i^2}m_i^c+o_p\left(\frac{n}{m^2}\right).
\end{equation*}
The first sum will be kept as it is, but the second needs more attention.
Assuming that $n_i>\frac{n}{b^{sL}}$ and Taylor expanding $m_i$ as
\[m_i^c=m^c+O(m^{c-1}\log m)\]
we calculate
\begin{align*}
    \sum_{i=1}^{b^L}\frac{n_ir(n_i)}{m_i^2}m_i^c &=(m^c+O(m^{c-1}\log m))\sum_{i=1}^{b^L}\frac{n_ir(n_i)}{m_i^2}\\
    &=(m^c+O(m^{c-1}\log m))(\frac{n\zeta}{m^2}+o_p(\frac{n}{m^2})).
\end{align*}
The error terms work out to
\begin{equation*}
        O(m^{c-1}\log m)\frac{n\zeta}{m^2}=O(nm^{c-3}\log m)
    =o(nm^{c-2})
    =o(nm^{-r/k-1})
\end{equation*}
and
\[m^c o_p\left(\frac{n}{m^2}\right)=o_p(nm^{c-2})=o_p(nm^{-r/k-1}).\]
Using \eqref{eq_bound_n_i} the contribution to this sum from $i$ such that $n_i\leq n/b^{sL}$ is negligible and so the first part of the lemma is proven. To deduce the behaviour of the terms of type 3 from this, substitute $N_i=\alpha n_i+o_p(n_i\log^{-1}n_i)$ from Assumption \ref{assumption2} and note that the sum cancels.
\end{proof}
\begin{proof}[Proof of Lemma \ref{Type_4_Lemma} (Type 4)]
    Using Lemma \ref{Lemma_incompleteGammaBoundsExpectation} and Lemma \ref{Type_3_Lemma} we can rewrite 
    \begin{align*}
        &\sum_{i=1}^{b^L}(\Upsilon(T_i)-N_im_i)m_i^{-r/k-1}\Gamma\left(\frac{r}{k},\frac{m_i\Lambda_i^k}{k!}\right)\\
        &=\left(\zeta n m^{-r/k-1}+o_p(n m^{-r/k-1})\right)O_{L^1}(Lm^{-1})\\
        &=O_{L^1}(Lnm^{-r/k-2})\\
        &=o_p(n m^{-r/k-1}).
    \end{align*}
\end{proof}

\begin{proof}[Proof of Lemma \ref{Type_5_Lemma} (Type 5)]
   Assume that $n_i>n/b^{sL}$ and expand $m_i^c$ into $m^c+O(m^{c-1}\log m)$. Use this expansion together with \cite[Corollary 2.2]{NovelCharacteristicsHolmgren17} to get
    \[ \sum_{i=1}^{b^L}\frac{\sum_{v\text{ good}}(d_i(v)-m_i)^2}{m_i^3}m_i^c=(m^c+O(m^{c-1}\log m))\left(\frac{\mu^{-2}\sigma^2\alpha n}{m^2}+o_p\left(\frac{n}{m^2}\right)\right).\]
    The error term calculations are the same as the ones in Lemma \ref{Type_3_Lemma} above. The contribution of small subtrees ($n_i\leq n/b^{sL}$) is negligible by \eqref{eq_bound_n_i} in combination with \cite[Corollary 2.2]{NovelCharacteristicsHolmgren17}; this proves the lemma.
\end{proof}

\begin{proof}[Proof of Lemma \ref{Type_6_Lemma} (Type 6)]
    We aim to bound
    \begin{equation}
        \sum_{i=1}^{b^L}(\sum_{v\text{ good}}(d_i(v)-m_i)^2)m_i^{-r/k-2}\Gamma\left(\frac{r}{k},\frac{m_i\Lambda_i^k}{k!}\right).
    \end{equation}
  Using Lemma \ref{Lemma_incompleteGammaBoundsExpectation} and Lemma \ref{Type_5_Lemma} this is
    \begin{equation}
        \left(\sigma^2 \alpha n m^{-r/k-1}+o_p(nm^{-r/k-1})\right)O_{L^1}(Lm^{-1})=O_{L^1}(Lnm^{-r/k-2})=o_p(n m^{-r/k-1}).
    \end{equation}
    
\end{proof}

\section{Convergence of the triangular array}
As in \cite{HOLMGREN_2010_RandomrecordsAndCuttingsInBinarySearchTrees_18}, \cite{Janson_randomRecordsAndCuttingsInCompleteBinarytrees_2004_21}, \cite{1cutHolmgren} and \cite{Cai2018CuttingRN_kcut_CaiHolmgren} the proof of Theorem \ref{mainTheorem} relies on Theorem \ref{Theorem_Kallenberg}, a classical result for the convergence of sums of triangular arrays to infinitely divisible distributions; see for example the book by Kallenberg \cite[Theorem 15.28]{Kallenberg_2nd_edition_24}. The following theorem is the key step in this:
\begin{theorem}\label{theorem_convergenceOfArray}
        For any constant $h>0$, large enough $\beta$, and $L=\lfloor\beta\log_b \log n\rfloor$, as $n\to\infty$ the following statements hold:
        \begin{align}
            &\sup_{v,d(v)\leq L} \P (\xi_v>x|\Omega_L)\xrightarrow{a.s}0\quad\text{for every }x>0\,\label{eq_delta0_sup}\\
            &\Delta_1:=\sum_{d(v)\leq L}\P (\xi_v>x|\Omega_L)\xrightarrow{p}\nu(x,\infty) :=\frac{\mui}{x}\Gamma\left(\frac{r}{k}+1\right) \quad\textit{for every }x>0,\\
            &\Delta_2:= \sum_{d(v)\leq L}\E(\xi_v\mathbf{1}[\xi_v\leq h]|\Omega_L)\textcolor{black}{-D}-D'\nonumber\\
            &\quad\,\xrightarrow{p} C_{\Delta_2}+\Gammarkp\mui \log h +o(1)\\
            &\Delta_3:=\sum_{d(v)\leq L}\Var(\xi_v\mathbf{1}[\xi_v\leq h]|\Omega_L)\xrightarrow{p}    \mu^{-1}h\,\Gamma\left(\frac{r}{k}+1\right)       
        \end{align}
where
\begin{equation}
    C_{\Delta_2}:=\Gammarkp\left(-\mui \log \mui -\mui \log \Gammark -\frac{\sigma^2-\mu^2}{2\mu^2}+\mui (\Psi_{r/k}-1)\right)
\end{equation}
and
\begin{equation}
     \Psi_{r/k}:=-\frac{1}{\Gammarkp}\int_0^\infty x^{r/k}e^{-x}\log Q\left(\frac{r}{k},x\right)dx.\label{eq_def_Psi}
\end{equation}
are constants.

\end{theorem}
\begin{remark}
    The constant $\Psi_{r/k}$ is discussed in the integrals section. In particular it is shown in Lemma \ref{lemma_Psi_is_constant} that it is in fact a constant.
\end{remark}

Before proving this, which requires multiple lemmas and a lot of work, we assume for now that it holds and use it to prove Theorem \ref{mainTheorem}.
\begin{proof}[Proof of Theorem \ref{mainTheorem} and Theorem \ref{mainTheorem2}]
    Define the measure $\nu(x):=1-\nu(x,\infty)$. From the definition of $\nu(x,\infty)$ above we have $\frac{d\nu(x)}{dx}=\Gammarkp\frac{\mui}{x^2}$ and so we can calculate the integrals
    \[\int_0^h x^2 d\nu(x)=\int_0^h\Gammarkp \mui dx=\Gammarkp\mui h\]
    and
    \[\int_h^1xd\nu(x)=\int_h^1\Gammarkp\frac{\mui}{x}dx=-\Gammarkp\mui\log h.\]
    We now set the constants
    \[a=0,\quad b=C_{\Delta_2},\]
    so we have that
    \[\Delta_2\xrightarrow{p} b-\int_h^1xd\nu(x)\]
    and
    \[\Delta_3\xrightarrow{p}\Gammarkp\mui h = \textcolor{black}{a+}\int_0^h x^2 d\nu(x).\]

      There are two remaining points that need arguing before actually using Theorem \ref{Theorem_Kallenberg} to show convergence to a random variable $W_{r,k}$. First is the conditioning on $\Omega_L$, and second is the fact that Theorem \ref{theorem_convergenceOfArray} is stated using convergence in probability, and not in the standard deterministic pointwise sense as a priori required by Kallenberg's limit theorem. As argued in \cite{HOLMGREN_2010_RandomrecordsAndCuttingsInBinarySearchTrees_18} the conditioning does not affect the distribution of $W_{r,k}$. The second point is also handled in \cite{HOLMGREN_2010_RandomrecordsAndCuttingsInBinarySearchTrees_18} by either using subsequences or Skorokhod's coupling theorem. Since the limiting quantities are deterministic, this shows that the probabilistic convergence in Theorem \ref{theorem_convergenceOfArray} is enough for the convergence in distribution to the random variable $W_{r,k}$ to hold.
  
    Now by Theorem \ref{Theorem_Kallenberg} the sum $\sum \xi+\sum \xi'$ converges in distribution to a random variable $W_{r,k}$ that has an infinitely divisible distribution with Lévy–Khintchine triplet $(0,b,\nu)$. By the Lévy–Khintchine formula \cite{Sato_1999_LevyProcessesAndInfinitelyDivisibleDistributions} its characteristic function is
    \begin{equation}
        \exp\left(itb+\int_\R \left(e^{itx}-1-itx\mathbf{1}[|x|<1]\right)\nu(dx)\right).
    \end{equation}
    Inserting the defined $b$ and $\nu$ and integrating proves Theorem \ref{mainTheorem} when noting that

            \begin{equation}
       \frac{C_{\Delta_2}}{\mui\Gammarkp}+1-\gamma=C_{r,k}.
    \end{equation}
 For Theorem \ref{mainTheorem2} consider that
    \begin{equation}
        \begin{aligned}
                   &\frac{k m^{\frac{1}{k}+1}}{\alpha (k!)^{1/k}n}\left(X(T^n)-\sum_{r=1}^k f_{n,r,k}\right)\\
       &=\frac{k m^{\frac{1}{k}+1}}{\alpha (k!)^{1/k}n}\left(X_1(T^n)- f_{n,1,k}\right)+\sum_{r=2}^k \frac{a_1 k}{(k!)^{1/k}}m^{\frac{1-r}{k}}\frac{m^{r/k+1}}{\alpha a_1 n}\left(X_r(T^n)-f_{n,r,k}\right)\\
       &=\frac{k m^{\frac{1}{k}+1}}{\alpha (k!)^{1/k}n}\left(X_1(T^n)- f_{n,1,k}\right)+o_p(1)\xrightarrow{d}-W_{1,k}.
        \end{aligned}
    \end{equation}
\end{proof}

We have previously defined $\Omega_j$ as the $\sigma$-field generated by $\{n_v,d(v)\leq j\}$ and $\G_j$ as the $\sigma$-field generated by $\{W_{r,v},r\in [j]\}$, $d(v)=j$. Recall that $m:=\mu^{-1}\log n$, and write
\begin{equation*}
    \hat{n}_v:=n\prod_{i=1}^{d(v)} W_{i,v}\quad\text{and}\quad \hat{\xi_v}:=\frac{m\hat{n_v}}{n}\Gamma\left(\frac{r}{k},\frac{mY_{k,v}^k}{k!}\right).\
\end{equation*}
Recalling the definition of $\tau_{i,v}:=-\sum_{j=1}^i \log W_{j,v}$ we get the relation
\begin{equation}
    \tau_{i,v} =\log \frac{n}{\hat{n}_v}.
\end{equation}
Within the context of a particular $\xi_v$ we can without problem write $\tau_i$, again ignoring the vertex index.
We now present the main lemmas needed. Recall the definition of $D_1$ in \eqref{eq_D1_def} and $D$ in \eqref{eq_D_def}.
Let
\begin{equation}
    \phi_L:=\sum_{d(v)=L}\frac{\hat{n}_v\log(\hat{n}_v/n)}{\mu^{-1}\log^2 n}.
\end{equation}

\begin{lemma}\label{lemma_4.1}
For $c\in \{-\frac{r}{k},-\frac{r}{k}-1,-\frac{r}{k}-\frac{j}{k}\}$ and $j\in[k]$ it holds that
\begin{equation}\label{eq_temp_4}
    \sum_{d(v)=L}n_v m_v^{c}=nm^{c}+c m^{c+1}\sum_{d(v)=L}\frac{n_v\log\frac{n_v}{n}}{\mui \log^2 n}+o\left(\frac{n}{m^{-c+1}}\right)
\end{equation}
and so
\begin{equation}
    D=D_1-\Gammarkp \frac{m^2}{n} \phi_L +o(1)
\end{equation}
\end{lemma}

\begin{lemma}
\label{Lemma_goToHatVersion}
    For any constant $h>0$, large enough $\beta$, and $L=\lfloor\beta\log_b \log n\rfloor$, as $n\to\infty$ the following statements hold:
    \begin{align*}
        \sum_{d(v)\leq L}\P(\xi_v>x|\Omega_L)&= \sum_{d(v)\leq L}\P(\hat{\xi}_v>x|\G_L)+o_p(1),\\
         \sum_{d(v)\leq L}\E(\xi_v\mathbf{1}[\xi_v\leq h]|\Omega_L)&=\sum_{d(v)\leq L}\E(\hat{\xi}_v\mathbf{1}[\hat{\xi}_v\leq h]|\G_L)+o_p(1),\\
         \sum_{d(v)\leq L}\Var(\xi_v\mathbf{1}[\xi_v\leq h]|\Omega_L)&=\sum_{d(v)\leq L}\Var(\hat{\xi}_v\mathbf{1}[\hat{\xi}_v\leq h]|\G_L)+o_p(1).
    \end{align*}
\end{lemma}

We will also use the following notation
\begin{align}
    \Phi_L&:= D_1-\Gammarkp \frac{m^2}{n} \phi_L\\
    R_1&:=\sum_{d(v)\leq L}\P(\hat{\xi}_v>x|\G_L)\\
    R_2&:=\sum_{d(v)\leq L}\E(\hat{\xi}_v\mathbf{1}[\hat{\xi}_v\leq h]|\G_L)-\Phi_L\\
    R_3&:=\sum_{d(v)\leq L}\Var(\hat{\xi}_v\mathbf{1}[\hat{\xi}_v\leq h]|\G_L).
\end{align}

\begin{lemma}\label{Lemma_expectationR}
    For any constant $h>0$, large enough $\beta$, and $L=\lfloor\beta\log_b \log n\rfloor$, as $n\to\infty$ the following statements hold:
    \begin{align*}
        \E(R_1)=&\frac{\mui}{x}\Gamma\left(\frac{r}{k}+1\right)+o(1)=\nu(x,\infty)+o(1) \quad\text{for every }x>0,\\
         \E(R_2)=&D'+C_{\Delta_2}+\Gammarkp\mui \log h +o(1).\\
        \E(R_3)=&\mu^{-1}h\,\Gamma\left(\frac{r}{k}+1\right)+o(1).
    \end{align*}
\end{lemma}
We will also need to define three similar expressions to the ones above. Let
\[l:=\lfloor \frac{\log\log n}{\log\log\log n}\rfloor\]
and write
\begin{align*}
        S_1&:=\sum_{l\leq d(v)\leq L}\P(\hat{\xi}_v>x|\G_L)\\
    S_2&:=\sum_{l\leq d(v)\leq L}\E(\hat{\xi}_v\mathbf{1}[\hat{\xi}_v\leq h]|\G_L)-\Phi_L\\
    S_3&:=\sum_{l\leq d(v)\leq L}\Var(\hat{\xi}_v\mathbf{1}[\hat{\xi}_v\leq h]|\G_L).
\end{align*}
\begin{lemma}\label{Lemma_VarExpS}
    For any constant $h>0$, large enough $\beta$, $l=\lfloor \frac{\log\log n}{\log\log\log n}\rfloor$ and $L=\lfloor\beta\log_b \log n\rfloor$, it holds that, for $i\in\{1,2,3\}$, as $n\to\infty$:
    \begin{equation}
        \Var(\E(S_i|\G_l))\to 0.
    \end{equation}
\end{lemma}
\begin{lemma}\label{Lemma_ExpVarS}
        For any constant $h>0$, large enough $\beta$, $l=\lfloor \frac{\log\log n}{\log\log\log n}\rfloor$ and $L=\lfloor\beta\log_b \log n\rfloor$, it holds that, for $i\in\{1,2,3\}$, as $n\to\infty$:
    \begin{equation}
        \E(\Var(S_i|\G_l))\to 0.
    \end{equation}
\end{lemma}

Our aim is to follow the steps taken in the 1-cut case \cite{1cutHolmgren}. The following lemma, closely resembling the complete binary case \cite{Cai2018CuttingRN_kcut_CaiHolmgren}, highlights the differences.
\begin{lemma}
\label{CAIEquations}
We have
    \begin{align*}
        \P(\hat{\xi}_v>x|\G_L)&=G_1\left(x,\log \frac{n}{\hat{n}_v}\right)(1+o(1))\\
        \E(\hat{\xi}_v\mathbf{1}[\hat{\xi}_v\leq h]|\G_L)&=G_2\left(\frac{\Gammark m\hat{n}_v}{n}\wedge h,\log \frac{n}{\hat{n}_v}\right)(1+o(1))\\
        \Var(\hat{\xi}_v\mathbf{1}[\hat{\xi}_v\leq h]|\G_L)&=G_3\left(\frac{\Gammark m\hat{n}_v}{n}\wedge h,\log \frac{n}{\hat{n}_v}\right)(1+o(1))
    \end{align*}
    where
  \renewcommand{\Qi}{Q^{-1}\left(\frac{r}{k},\frac{x}{\Gammark m} e^z\right)}
        \begin{align}
        G_1(x,z):=&\frac{1}{m}Q^{-1}\left(\frac{r}{k},\frac{x}{\Gammark m} e^z\right)\\
        G_2(x,z):=&e^{-z}\Gamma\left(\frac{r}{k}+1,Q^{-1}\left(\frac{r}{k},\frac{x}{\Gammark m} e^z\right)\right)\\
        &-\frac{x}{m}\,Q^{-1}\left(\frac{r}{k},\frac{x}{\Gammark m} e^z\right)\nonumber\\
        G_3(x,z):=&\frac{2x}{e^z}\exp\left(-\Qi\right)\Qi^{r/k}\\
    &-\frac{rm}{k}e^{-2z}\Gamma\left(\frac{r}{k},\Qi\right)^2\nonumber\\
    &-\frac{x^2}{m}\Qi\nonumber\\
    &-2^{1-2r/k}me^{-2z}\Gamma\left(\frac{2r}{k},2\Qi\right)\nonumber\\
    &+\frac{2rx}{k}e^{-z}\Gamma\left(\frac{r}{k},\Qi\right)\nonumber
    \end{align}
\end{lemma}

For the calculations in the proofs of the above lemmas we will need the following lemma that allows us to change some specific sums from $\sum_{j=1}^L$ to $\sum_{j=1}^\infty$ by bounding their difference.
\begin{lemma}\label{lemma_Lsum_to_infsum}
    For any $s>1$ there is a $\delta$ such that
    \begin{equation}
        \sum_{i=L+1}^\infty b^i \P\left(\tau_i\leq \log c\right)=O(m^{-\delta \beta +s}).
    \end{equation}
    In particular
        \begin{equation}
        \int_0^{\log c}\frac{d}{dt}\left(G_j(x,t)\right) \sum_{i=L+1}^\infty b^i  \P\left(\tau_i\leq t\right) dt=o(1),\quad \text{for $j\in \{1,2,3\}$}.
    \end{equation}
\end{lemma}
We can now prove Theorem \ref{theorem_convergenceOfArray} using the stated lemmas.
\begin{proof}[Proof of Theorem \ref{theorem_convergenceOfArray}]
    We start by showing
    \eqref{eq_delta0_sup}. By Lemma \ref{Lemma_goToHatVersion}, Lemma \ref{CAIEquations} and \eqref{eq_G_1_bound} we directly get that $\P({\xi}_v>x |\Omega_L)=o(1)$ for any vertex $v$.
    Next, we argue that 
    \begin{equation}\label{eq_R_is_S}
        R_i=S_i+o(1)
    \end{equation}
    for $i\in[3] $ which follows from $\P({\xi}_v>x |\Omega_L)=o(1)$. Using the variance formula $\Var(X)=\E(\Var(X|\mathcal{G}))+\Var(\E(X|\mathcal{G}))$ for any random variable $X$ and sub-$\sigma$-algebra $\mathcal{G}$ we obtain from Lemma \ref{Lemma_VarExpS} and Lemma \ref{Lemma_ExpVarS} that
    \begin{equation}\label{eq_var_S_to_0}
        \Var(S_i)=\E(\Var(S_i|\mathcal{G}_l))+\Var(\E(S_i|\mathcal{G}_l))\to 0.
    \end{equation}
    By Chebyshev's inequality the remaining statements of Theorem \ref{theorem_convergenceOfArray} follow from Lemma \ref{Lemma_goToHatVersion} and Lemma \ref{Lemma_expectationR} together with \eqref{eq_R_is_S} and \eqref{eq_var_S_to_0}.
\end{proof}

\section{Proving the lemmas}
In the proofs below we use the following notation for readability
\begin{equation}
    c:=\frac{\Gammark m}{h},\quad
    Q_i:=Q^{-1}\left(\frac{r}{k},\ci e^{t}\right)
\end{equation}
where we recall that $Q^{-1}$ is the inverse of the regularised upper incomplete gamma function (see Appendix~\ref{appendix} for details).

\begin{proof}[Proof of Lemma \ref{CAIEquations}]
    The equations follow from the same calculations as in the complete binary case \cite{Cai2018CuttingRN_kcut_CaiHolmgren}. In particular \cite[Equations (5.11), (5.30), (5.49)]{Cai2018CuttingRN_kcut_CaiHolmgren} treat $n_v$ as deterministic. In our case we have replaced $n_v$ by $\hat{n_v}$ but when conditioned on $\G_L$ these are also deterministic and in all other aspects the random variables $\xi$ are the same. We omit the detailed calculations.
\end{proof}

\begin{proof}[Proof of Lemma \ref{lemma_Lsum_to_infsum}.]
    The first statement is given directly by \cite[Equation (2.44)]{1cutHolmgren}. We use this to prove the remaining statements. First, note that by the first statement and that $\P(\tau_i\leq t)$ is increasing in $t$ we have
    \begin{equation}\label{eq_temp_9}
        \int_0^{\log c}\frac{d}{dt}\left(G_j(x,t)\right)\sum_{i=L+1}^\infty b^i  \P\left(\tau_i\leq t\right)dt\leq O(m^{-\delta \beta +s}) \int_0^{\log c}\frac{d}{dt}\left(G_j(x,t)\right)\, dt.
    \end{equation}
    Now by the fundamental theorem of calculus
    \begin{equation}
        \int_0^{\log c}\frac{d}{dt}\left(G_j(x,t)\right)\, dt =G_j(x,\log c)-G_j(x,0)=-G_j(x,0)+o(1)
    \end{equation}
    since $G_j(x,\log c)=o(\log c/m)=o(1)$ for all $j$. 
    We proceed to show for each $j$ that $G_j(x,0)$ is small enough.
    Using \eqref{eq_Qi_ineq}
    \begin{equation}\label{eq_G_1_bound}
        G_1(h,0)=\frac{Q^{-1}\left(\frac{r}{k},\ci e^0\right)}{m}
        \leq \frac{\log c e^{-0}}{m}
        =\frac{\log c}{m}
        =o(1).
    \end{equation}
    As $z\to 0$ we have that $Q^{-1}(a,z)\to\infty$ and so $\Gamma\left(\frac{r}{k}+1,Q^{-1}\left(\frac{r}{k},z\right)\right)\xrightarrow{z\to 0} 0$.
    Combined with \eqref{eq_G_1_bound} this shows that 
    \begin{equation}
        \label{eq_G_2_bound}
    G_2(h,0)=o(1).
    \end{equation}
    A similar argument term by term gives that 
    \begin{equation}
        \label{eq_G_3_bound}
        G_3(h,0)=o(1)
    \end{equation} after noting that by \eqref{eq_Gamma_ineq} and \eqref{eq_Qi_ineq}
    \begin{equation}
        \begin{aligned}
                    m\Gamma(2r/k,2Q^{-1}(r/k,\ci))&\leq m\Gamma(2r/k)\exp\left(-2Q^{-1}(r/k,\ci)\right)\\
        &\leq m\Gamma(2r/k)\exp\left(-2\Gammarkp^{k/r}\log ac\right)\\
        &=O(m^{1-2\Gammarkp^{k/r}})\\
        &=o(1),
        \end{aligned}
    \end{equation}
    where the last step follows from the fact that $\Gamma(x+1)^{1/x}>0.5$ for $x>0$.
    Combining these bounds with \eqref{eq_temp_9} and choosing $\beta$ big enough so that $-\delta\beta+s<0$ finishes the lemma. 
    \end{proof}

\begin{proof}[Proof of Lemma~\ref{lemma_4.1}]
    Using a Taylor expansion yields
    \begin{align*}
        n_v m_v^{c}&=\frac{n_v}{\mu^{c}\log^{-c} n_v}\\
        &=\frac{n_v}{\mu^{c}\left(\log n\left(1+\frac{\log(n_v/n)}{\log n}\right)\right)^{-c}}\\
        &=\frac{n_v}{m^{-c}\left(1+\frac{\log(n_v/n)}{\log n}\right)^{-c}}\\
        &=\frac{n_v}{m^{-c}}+c m^c\frac{n_v\log\frac{n_v}{n}}{\log n}+O\left(\frac{n_v\log^2\frac{n_v}{n}}{m^{-c}\log^2 n}\right)\\
        &=\frac{n_v}{m^{-c}}+cm^c \frac{n_v\log\frac{n_v}{n}}{\log n}+O\left(\frac{n_v L^2}{m^{-c}m^2}\right).
    \end{align*}
    where $\log \frac{n_v}{n}=O(L)$ whenever $1>\frac{n_v}{n}> b^{-\delta L}$ for any $\delta$ large enough. The contribution from subtrees where this is not true is negligible by \eqref{eq_bound_n_i}, so summing over all vertices with depth $L$ gives
    \begin{equation}
    \sum_{d(v)=L}n_v m_v^{c}=nm^{c}+c m^{c+1}\sum_{d(v)=L}\frac{n_v\log\frac{n_v}{n}}{\mui \log^2 n}+o\left(\frac{n}{m^{-c+1}}\right)
\end{equation}
which proves \eqref{eq_temp_4}.
Now consider $D$ as in \eqref{eq_D_def}
and apply this first statement term-wise. Rewriting every term and some bookkeeping produces
\[D=D_1+D_2\phi_L +o(1)\]
where
\[D_2:=\frac{m^2}{n}\left(-\frac{r}{k} d_1+\left(-\frac{r}{k}-1\right)d_2 m^{-1}+\sum_{j=1}^k \left(-\frac{r}{k}-\frac{j}{k}\right)d_3 m^{-j/k}+\sum_{j=1}^k\sum_{q=j}^k \left(-\frac{r}{k}-\frac{q}{k}\right)d_4 m^{-q/k}\right).\] 
However,
\[\phi_L=O\left(\frac{n L}{m^2}\right)\]
and so all but the leading terms of $D_2$ become part of the error term. Remembering that, by construction, $d_1=\Gammark$ we get the wanted scaling factor in front of $\phi_L$. Worth noticing is that $D_1$ is completely deterministic and won't affect the analysis, while the factor in front of $\phi_L$ only differs from the 1-cut case by a factor $\Gammarkp$.
\end{proof}
\begin{proof}[Proof of Lemma \ref{Lemma_goToHatVersion}]
   
    By \cite[Equation (2.36)]{1cutHolmgren} we have that
    \begin{equation}\label{eq_temp_1}
        \P\left(|n_v-\hat{n_v}|>n^{0.6}|\Omega_L\right)\leq n^{-0.19}.
    \end{equation}
    By the union bound with high probability the bound \eqref{eq_temp_1} holds for all $v$ up to level $L$. Now note that by the proof of Lemma \ref{CAIEquations} we also have
        \begin{align*}
        \P({\xi}_v>x|\Omega_L)&=G_1\left(x,\log \frac{n}{{n}_v}\right)(1+o(1))\\
        \E({\xi}_v\mathbf{1}[{\xi}_v\leq h]|\Omega_L)&=G_2\left(\frac{\Gammark m{n}_v}{n}\wedge h,\log \frac{n}{{n}_v}\right)(1+o(1))\\
        \Var({\xi}_v\mathbf{1}[{\xi}_v\leq h]|\Omega_L)&=G_3\left(\frac{\Gammark m{n}_v}{n}\wedge h,\log \frac{n}{{n}_v}\right)(1+o(1)).
    \end{align*}
    For two points $0<z<y<1$ we have the bound
    \begin{equation}
        |Q^{-1}(a,z)-Q^{-1}(a,y)|\leq\Gamma(a)e^{Q^{-1}(a,z)}Q^{-1}(a,z)^{1-a}|z-y|
    \end{equation}
    by calculating the derivative of $Q^{-1}$ and noticing that it is negative and decreasing. Using \eqref{eq_Qi_ineq} this is 
    \[O\left(\log(1/z)^{1-a}\frac{|z-y|}{z}\right).\]
    Similarly we can obtain the bound
    \[|\Gamma(a,z)-\Gamma(a,y)|\leq e^{-z}z^{a-1}|z-y|.\]
    Combining these bounds together with \eqref{eq_temp_1} and the definitions of $G_i$, working through the calculations using that the incomplete gamma function is by definition (see Appendix~\ref{appendix}) bounded by the gamma function and is thus $O(1)$ yields that the wanted differences are all $o(1)$, proving the lemma. 
\end{proof}

\begin{proof}[Proof of Lemma \ref{Lemma_expectationR}]
The calculations will follow a common structure. For $j\in [3]$ we are considering the functions $G_j$ defined in Lemma \ref{CAIEquations}. We will split $G_2$ and $G_3$ into two distinct cases each using that
\begin{equation}\label{eq_generalCaseSplit}
    \begin{aligned}
            G_j\left(\frac{\Gammark m\hat{n}_v}{n}\wedge h,\log \frac{n}{\hat{n}_v}\right)=&G_j\left(\frac{\Gammark m\hat{n}_v}{n},\tau_{i,v}\right)\mathbf{1}\left(\log c\leq \tau_{i,v}\right)\\
    &+G_j(h,\tau_{i,v})\mathbf{1}\left(\tau_{i,v}<\log c\right).
    \end{aligned}
\end{equation}
The first of these terms will simplify significantly since $Q^{-1}(a,1)=0$ for any $a$. The expectation of the second term summed over all vertices up to level $L$ will be calculated using integration by parts twice and Lemma \ref{lemma_Lsum_to_infsum} to handle the missing tail of the renewal function as
\begin{equation}\label{eq_integration_by_parts}
    \begin{aligned}
           & \E\left(\sum_{i=1}^{L}b^{i}G_j(h,\tau_{i})\mathbf{1}\left(\tau_{i,v}<\log c\right)\right)\\
    &=\sum_{i=1}^{L}b^{i} \int_0^{\log c} G_j(h,t)\, d\P(\tau_i<t)\\
    &=G_j(h,t)\sum_{i=1}^{L}b^{i} \P(\tau_i<t)\Bigg|_{0}^{\log c}-\int_0^{\log c}\frac{d}{dt}\left(G_j(h,t)\right)\sum_{i=1}^{L}b^{i}\P(\tau_i<t)\,dt\\
    &=G_j(h,t)U(t)\Bigg|_{0}^{\log c}-\int_0^{\log c}\frac{d}{dt}\left(G_j(h,t)\right)U(t)\,dt\\
   &= G_j(h,t)U(t)\Bigg|_{0}^{\log c}-(1+o(1))\mui \int_0^{\log c}\frac{d}{dt}\left(G_j(h,t)\right)e^t\,dt\\
   &= G_j(h,t)U(t)\Bigg|_{0}^{\log c}-(1+o(1))\mui\left( G_j(h,t)e^t\Bigg|_0^{\log c}- \int_0^{\log c}G_j(h,t) e^t\,dt\right)\\
   &=G_j(h,t)\left(U(t)-(1+o(1))e^t\right)\Bigg|_{0}^{\log c}+(1+o(1))\mui \int_0^{\log c}G_j(h,t) e^t\,dt+o(1)\\
    &=(1+o(1))\mui \int_0^{\log c}e^t G_j(h,t)\, dt+o(1)
    \end{aligned}
\end{equation}
using that $G_j(h,0)=o(1)$ from \eqref{eq_G_1_bound}, \eqref{eq_G_2_bound} and \eqref{eq_G_3_bound} together with $G_j(h,\log c)=o(\log c/m)$ and $U(\log c)-(1+o(1))e^{\log c}=o(c)=o(m)$.

\color{black}
    We start with $\E(R_1)$. Recall that $\tau_i=-\sum_{j=1}^i \log W_{j,v}$. Rewrite
    \[G_1(h,\log \frac{n}{\hat{n}_v})=\frac{1}{m}Q^{-1}\left(\frac{r}{k},\ci e^{\tau_i}\right).\]
    Calculate using integration by parts as in \eqref{eq_integration_by_parts} 
    \begin{equation}\label{E(R_1)}
        \begin{aligned}
                    \E(R_1)&=\E(\P(\hat{\xi}_v>h|\G_L)) \\
        &=(1+o(1))\mui\color{black} \frac{1}{m}\int_0^{\log c}Q_i  e^t dt+o(1)\\
        &= (1+o(1))\color{black} \frac{\mui}{m}c\frac{r}{k}+o(1)\\
        &=\frac{\mui}{h}\Gamma\left(\frac{r}{k}+1\right)+o(1)
        \end{aligned}
    \end{equation}
    where the integral is calculated in Corollary \ref{corollary_easy_integral}. Exchanging $h$ for $x$ in this calculation gives the desired result for $R_1$, with the sole reason for involving $h$ being to keep the definitions of $c$ and $Q_i$ consistent.

    We continue with $\E(R_2)$. Start by rewriting 
    \begin{equation}
        G_2\left(\frac{\Gammark m\hat{n}_v}{n}\wedge h,\tau_i\right)=G_2(h)\mathbf{1}[\tau_i<\log c]+G_2\left(\Gammark me^{-\tau_i}\right)\mathbf{1}[\tau_i>\log c]
    \end{equation}
    and denote these terms $E_1$ and $E_2$. Start by handling $E_2$ which directly simplifies to
    \[E_2=e^{-\tau_i}\Gammarkp\cdot\mathbf{1}[\tau_i>\log c].\]
    Using integration by parts this gives the expectation with similar calculations as in \cite[Equation (2.49)]{1cutHolmgren}
    \begin{align*}
        \E\sum_{i=0}^L b^i E_2&=\Gammarkp \left(L-\int_0^{\log c}\sum_{i=1}^L b^i e^{-t}\P(\tau_i\leq t)dt+o(1)\right)\\
        &=\Gammarkp\left(L-\mui\log c -\frac{\sigma^2-\mu^2}{2\mu^2}\right)+o(1).
    \end{align*}

    We now move on to $E_1$. Integration by parts as in \eqref{eq_integration_by_parts} gives
    \begin{align*}
        \E\sum_{i=0}^L b^i E_1&=(1+o(1))\color{black}\,\mui \int_0^{\log c} e^t G_2(h,t)dt+o(1)\\
        &=(1+o(1))\color{black}\,\mui \int_0^{\log c} \Gamma\left(\frac{r}{k}+1,Q_i\right)-\frac{h}{m}e^tQ_i dt+o(1 ).
    \end{align*}
    The integrals are handled in Lemma \ref{lemma_integral_give_Psi} and Corollary \ref{corollary_easy_integral}. We get
    \begin{equation}
        \E\sum_{i=0}^L b^i E_1=\mui\Gammarkp\Psi_{r/k}-\mui\Gammarkp+o(1).
    \end{equation}

    Combining $\E\left( E_1\right) +\E \left(E_2\right)$ leads to the conclusion that
    \begin{equation}\label{almostR2butwithoutPhi}
        \begin{aligned}
             \E\left(\sum_{d(v)\leq L}\E(\hat{\xi}_v\mathbf{1}[\hat{\xi}_v\leq h]|\G_L)\right)&=\Gammarkp\left(L-\mui\log c -\frac{\sigma^2-\mu^2}{2\mu^2}\right)\\
            &+\mui\Gammarkp\left(-1+\Psi_{r/k}\right)+o(1)   
        \end{aligned}
    \end{equation}
    The remaining part is handled as in \cite[Equation (2.52)]{1cutHolmgren} by rewriting
    \begin{equation}
        \begin{aligned}
            \phi_L:=&\sum_{d(v)=L}\frac{\hat{n}_v\log(\hat{n}_v/n)}{\mui\log^2 n}\\
            =&\sum_{d(v)=L}\frac{n\prod_{s=1}^L W_{s,v}\sum_{s=1}^L\log W_{s,v}}{\mui\log^2 n}.            
        \end{aligned}
    \end{equation}
    Using \eqref{eq_mu_def} we obtain
    \[\E(\Phi_L)=\E\left(D_1-\Gammarkp\frac{m^2}{n}\phi_L\right)=D_1+\Gammarkp L.\]
     
    Combining this with \eqref{almostR2butwithoutPhi} and recalling the definition of $R_2$ and that $c=\frac{\Gammark m}{h}$ we can now conclude that $\E (R_2)$ is as stated in the lemma.

    We continue with $\E(R_3)$. Start by rewriting 
    \begin{equation}
        G_3\left(\frac{\Gammark m\hat{n}_v}{n}\wedge h\right)=G_3(h)\mathbf{1}[\tau_i<\log c]+G_3\left(\Gammark me^{-\tau_i}\right)\mathbf{1}[\tau_i>\log c]
    \end{equation}
        and denote these terms $E_1$ and $E_2$. Start by handling $E_2$ which directly simplifies to
        \[C_{E_2}me^{-2\tau_i}\mathbf{1}[\tau_i>\log c]\]
        where
        \[C_{E_2}=\frac{r}{k}\Gamma\left(\frac{r}{k}\right)^2-2^{1-\frac{2r}{k}}\Gamma\left(\frac{2r}{k}\right)\] is a constant.
       We get, when again using integration by parts and Lemma \ref{lemma_Lsum_to_infsum}, the expectation
        \begin{align*}
           \E\sum_{i=0}^L b^i E_2&= (1+o(1))\color{black}\,C_{E_2}m\sum_{i=0}^L b^i \int_{\log c}^\infty e^{-2t} d\P(\tau_i<t)\\
          &= (1+o(1))\left(mC_{E_2}e^{-2t}U(t)\Bigg|_{\log c}^\infty +2\int_{\log c}^\infty e^{-2t}U(t)\,dt\right)\\
&= (1+o(1))\left(mC_{E_2}e^{-2t}\mui e^t\Bigg|_{\log c}^\infty +2\int_{\log c}^\infty e^{-2t}\mui e^t\,dt\right)\\
            &=\mui h \frac{C_{E_2}}{\Gammark}+o(1).
        \end{align*}
        Next we consider $E_1$.
        By the calculations in \eqref{eq_integration_by_parts} we obtain
        \begin{equation}
            \begin{aligned}
            \E\sum_{i=0}^{L}b^i E_1 &=(1+o(1))\int_0^{\log c} G_3(h,t)\mui e^t\, dt+o(1)\\
            &=h \mui 2^{1-2r/k}\frac{\Gamma\left(\frac{2r}{k}\right)}{\Gammark}+o(1)   
            \end{aligned}
        \end{equation}
        by Lemma \ref{lemma_very_specific_integral_difference} and Corollary \ref{corollary_easy_integral}. Combining the summed expectations of $E_1$ and $E_2$ gives that
        \begin{equation}
            \E(R_3)=\mui h \Gammarkp+o(1).
        \end{equation}
        This completes the proof of the lemma.
        \color{black}
       \end{proof}

\begin{proof}[Proof of Lemma \ref{Lemma_VarExpS}.] 
We will aim to prove that the inner expectation in the expression is asymptotically deterministic, yielding a vanishing variance. For any given vertex $v_i\in T$ at depth $d(v_i)=l$ the number of descendants at depth $j$ of $v_i$ is at most $b^{j-l}$. Recall the definition $\tau_{j,v}:=-\sum_{i=1}^j \log W_{i,v}$. For $v$ with $d(v)=j$, we use the notation $Z_{j-l,v}:=\tau_{j,v}-\tau_{l,v_i}=-\sum_{r=l+1}^j \log W_{r,v}.$ 
We will again use $G_1$, $G_2$ and $G_3$ defined in Lemma \ref{CAIEquations}. Consider that with the definition of $Z$ we have
\begin{align}
    G_1(x,\tau_{j,v})=G_1(x,\tau_{l,v_i}+Z_{j-l,v})
\end{align}
which when taking the expectation conditioned on everything up to level $l$ handles $Z$, but keeps $\tau_{j,v_i}$ as it is.
We will handle integrals of the following form, and thus reuse this calculation. It uses Lemma \ref{lemma_Lsum_to_infsum} and the same approach as in \eqref{eq_integration_by_parts} (in particular, the boundary terms in the repeated integration by parts vanish),
\begin{equation}\label{eq_vaianceLemmaGeneral_G_j}
    \begin{aligned}
        & \sum_{i=1}^{b^l}\sum_{j=l}^L b^{j-l}\int_0^{\log c-\tau_{l,v_i}}G_j(h,{\tau_{l,v_i}+t})d\P(Z_{j-l,v}<t)\\
        =&\sum_{i=1}^{b^l}\int_0^{\log c-\tau_{l,v_i}}\frac{d}{dt}\left(G_j(h,\tau_{l,v_i}+t)\right)\sum_{j=l}^L b^{j-l}\P(Z_{j-l,v}<t)dt\\
        =&(1+o(1))\sum_{i=1}^{b^l}\int_0^{\log c-\tau_{l,v_i}}\frac{d}{dt}\left(G_j(h,\tau_{l,v_i}+t)\right)U(t)dt\\
        =&(1+o(1))\mui\sum_{i=1}^{b^l}\int_0^{\log c-\tau_{l,v_i}}G_j(h,\tau_{l,v_i}+t)e^tdt\\
        =&(1+o(1))\mui\sum_{i=1}^{b^l}\int_{\tau_{l,v_i}}^{\log c}G_j(h,t)e^{t-\tau_{l,v_i}}dt\\
        =&(1+o(1))\mui\sum_{i=1}^{b^l}e^{-\tau_{l,v_i}}\left(\int_0^{\log c}G_j(h,t)e^{t}dt-\int_0^{\tau_{l,v_i}}G_j(h,t)e^{t}dt\right).
    \end{aligned}
\end{equation}
The first of these integrals is deterministic (and calculated in the previous lemma). Combined with $\sum_{i=1}^{b^l}e^{-\tau_{l,v_i}}=1+o(1)$ we only need to check that the second integral is asymptotically deterministic.
\color{black}
We begin with $S_1$. Taking inspiration from the calculations in \eqref{E(R_1)} we obtain 
    \begin{align*}
        \E(S_1|\mathcal{G}_l)=&\sum_{i=1}^{b^l}\sum_{j=l}^L b^{j-l}\int_0^{\log c-\tau_{l,v_i}}\frac{Q^{-1}\left(\frac{r}{k},\ci e^{\tau_{l,v_i}+t}\right)}{m}d\P(Z_{j-l,v}<t)\\
        =&(1+o(1))\mui\sum_{i=1}^{b^l}e^{-\tau_{l,v_i}}\left(\int_0^{\log c}\frac{Q_i}{m}e^{t}dt-\int_0^{\tau_{l,v_i}}\frac{Q_i}{m}e^{t}dt\right)\\
        \end{align*}
        Focusing on the second integral we use the bound \eqref{eq_Qi_ineq} to get
\begin{equation}\label{eq_temp5}
    \begin{aligned}
            \sum_{i=1}^{b^l}e^{-\tau_{l,v_i} }\int_0^{\tau_{l,v_i}} \frac{Q_i}{m}dt&\leq     \sum_{i=1}^{b^l}\frac{e^{-\tau_{l,v_i} }}{m}\int_0^{{\tau_{l,v_i} }} \log(ce^{-t}) dt\\
            &=\sum_{i=1}^{b^l}\frac{e^{-\tau_{l,v_i} }}{m}\left(e^{\tau_{l,v_i}}(\log c +1 -\tau_{l,v_i})-\log c-1\right)\\
            &=\frac{b^l (\log c+1)}{m}+\frac{(\log c+1)}{m}\sum_{i=1}^{b^l}e^{-\tau_{l,v_i}}+\sum_{i=1}^{b^l}\frac{\tau_{l,v_i}}{m}\\
            &=o(1)        
    \end{aligned}
\end{equation}
        where we in the last step again use that $\tau_{l,v_i}<\log c$. We conclude that all randomness  of $ \E(S_1|\mathcal{G}_l)$ vanishes.
    Moving on to $S_2$ we proceed similarly to the previous calculations and split the expectation $\E(\sum_{l\leq d(v)\leq L}\E(\hat{\xi}_v\mathbf{1}(\hat{\xi}_v\leq h)|\mathcal{G}_L)|\mathcal{G}_l)=F_1+F_2$. The following calculation for $F_2$ follows as in \cite[Equation (2.54)]{1cutHolmgren}.
    \begin{align}
       F_2= &\Gamma\left(\frac{r}{k}+1\right)\left(L-l-\mu^{-1}\log\left(c\right)-\frac{\sigma^2-\mu^2}{2\mu^2}-\sum_{i=1}^{b^l}\mu^{-1}\prod_{r=1}^{l}W_{r,v_i}\sum_{r=1}^{l}\log W_{r,v_i}\right)+o(1).\label{F_2final}
    \end{align}
    For $F_1$ we need to take some extra care. Looking at \eqref{eq_vaianceLemmaGeneral_G_j} we need to show that 
    \begin{equation}
        \sum_{i=1}^{b^l}e^{-\tau_{l,v_i}}\int_0^{\tau_{l,v_i}}G_2(h,t)e^{t}dt= \sum_{i=1}^{b^l}e^{-\tau_{l,v_i}}\int_0^{\tau_{l,v_i}}\Gamma\left(\frac{r}{k}+1,Q_i\right)-\frac{h}{m}Q_i dt
    \end{equation}
    is asymptotically deterministic. The second term in the integrand is handled as in \eqref{eq_temp5}.
Rewrite the remaining part as
\begin{align*}
    \Gamma\left(\frac{r}{k}+1,Q_i\right)&=\frac{r}{k}\Gamma\left(\frac{r}{k},Q_i\right)+Q_i^{r/k}e^{-Q_i}\\
    &=\Gammarkp \ci e^t +Q_i^{r/k}e^{-Q_i}.
\end{align*}
The first of the terms causes no problem since
\begin{equation}
    \sum_{i=1}^{b^l}e^{-\tau_{l,v_i}}\Gammarkp\int_0^{\tau_{l,v_i}}\ci e^t dt =o(1)
\end{equation}
the remaining term in the integrand is bounded using \eqref{eq_Qi_ineq} and that $\log^{r/k}(ce^{-t})\leq \log^{r/k}(c)$ on the domain of integration
\begin{equation}
    Q_i^{r/k}e^{-Q_i}\leq (k/r)^{\Gammarkp^{k/r}}\log^{r/k}(c)(\ci e^t)^{\Gammarkp^{k/r}}.
\end{equation}
Now, with $\Gammarkp^{k/r}\leq 1$ so that $e^{-\tau_{l,v_i}}e^{\Gammarkp^{k/r}\tau_{l,v_i}}\leq 1$
\begin{equation}\label{eq_temp_6}
    \begin{aligned}
        &  \sum_{i=1}^{b^l}e^{-\tau_{l,v_i}}\int_0^{\tau_{l,v_i}}\log^{r/k}(c)(\ci e^t)^{\Gammarkp^{k/r}}dt\\
       &= \frac{\log^{r/k}(c)}{c^{\Gammarkp^{k/r}}} \sum_{i=1}^{b^l}e^{-\tau_{l,v_i}}\frac{e^{\Gammarkp^{k/r}\tau_{l,v_i}}-1}{\Gammarkp^{k/r}}\\
       &\leq o(1)+\frac{b^l \log^{r/k} c}{\Gammarkp^{k/r} c^{\Gammarkp^{k/r}}}\\
       &=o(1).
    \end{aligned}
\end{equation}
   The remaining part to show the desired result for $S_2$ is the contribution of $\Phi_L$.
    As in \cite{1cutHolmgren} we get
        \begin{equation}
      \E(\Phi_L|\mathcal{G}_l)=D_1+\Gammarkp(L-l)-\Gammarkp \sum_{i=1}^{b^l}\mu^{-1}\prod_{r=1}^{l}W_{r,v_i}\sum_{r=1}^{l}\log W_{r,v_i}
    \end{equation}
    so this term completely cancels out all the random elements in (\ref{F_2final}).
    We  can now conclude that $\E(S_2|\mathcal{G}_l)$ is asymptotically deterministic. We turn our attention to $S_3$.

    Again, split the expectation into two parts $H_1+H_2$ but ignore multiplication by constants, so let $C$ denote a constant, not necessarily the same in each step.
    \begin{align*}
        H_1&= Cm \sum_{i=1}^{b^l}\sum_{j=l}^L b^{j-l}\int_0^\infty e^{-2(t+\tau_{l,v_i})}\mathbf{1}(t>\log c-\tau_{l,v_i})d\P(Z_{j-l,v}<t)\\
       &= Cm \sum_{i=1}^{b^l} e^{-2\tau_{l,v_i}}\mu^{-1}\int_{\log c-\tau_{l,v_i}}^\infty e^{-t}dt\\
        &=Cm\ci \sum_{i=1}^{b^l}\prod_{r=1}^l W_{r,v_i}\\
        &=C.\\
    \end{align*}
For $H_2$ we split the resulting integral as in \eqref{eq_vaianceLemmaGeneral_G_j}.
We focus on the second term which after integration by parts is
\[\sum_{i=1}^{b^l}e^{-\tau_{l,v_i}}\int_0^{\tau_{l,v_i}}e^t G_3(h,t) dt\color{black}\]
This integrand is then
\[2he^{-\Qi}\Qi^{r/k}-\frac{r}{k}\Gamma\left(\frac{r}{k}\right)mc^{-2}e^t-\frac{h^2}{m}e^t\Qi-2^{1-2r/k}\Gamma\left(\frac{2r}{k},2\Qi\right)+\frac{2r}{k}\Gamma\left(\frac{r}{k}\right)\ci e^t.\]
Two terms, $-\frac{r}{k}\Gamma\left(\frac{r}{k}\right)mc^{-2}e^t$ and $\frac{2r}{k}\Gamma\left(\frac{r}{k}\right)\ci e^t$, are $C\frac{e^t}{m}$ for some constants $C$ and integrate to $O(\frac{e^{\tau_{l,v_i}}}{m})$. One term, $\frac{h^2}{m}e^t\Qi$, is the same integral as in $S_1$ and is $O(\frac{e^{\tau_{l,v_i}}}{m})$ by \eqref{eq_temp5}. As in the calculation in Lemma \ref{lemma_very_specific_integral_difference}
\[\int_0^{\tau_{l,v_i}}-2^{1-2r/k}\Gamma\left(\frac{2r}{k},2\Qi\right)dt=2^{1-2r/k}\Gamma\left(\frac{2r}{k},2\Qi\right)\bigg|_0^{t=\tau_{l,v_i}}-\int_0^{\tau_{l,v_i}}2he^{-\Qi}\Qi^{r/k}dt\]
and so the unhandled terms in the remaining integrand cancel. We can thus simplify the integral to
\begin{equation}
    \sum_{i=1}^{b^l}e^{-\tau_{l,v_i}}  2^{1-2r/k}\Gamma\left(\frac{2r}{k},2\Qi\right)\bigg|_0^{t=\tau_{l,v_i}}+O\left(\frac{e^{\tau_{l,v_i}}}{m}\right).
\end{equation}
Evaluating $\Gamma\left(\frac{2r}{k},2Q_i\right)$ in $t=0$ yields an expression that converges to the constant $\Gamma(2r/k)$. Combining this with $\sum_{i^=1}^{b^l}e^{-\tau_{l,v_i}}O(e^{\tau_{l,v_i}}/m)=O(b^l/m)=o(1)$ lets us focus on (up to a constant factor)
\begin{equation}
      \sum_{i=1}^{b^l}e^{-\tau_{l,v_i}} \Gamma\left(\frac{2r}{k},2 Q^{-1}\left(\frac{r}{k},\ci e^{\tau_{l,v_i}}\right)\right).
\end{equation}
Using \eqref{eq_Gamma_ineq} and \eqref{eq_Qi_ineq} we obtain
\begin{equation}
    \begin{aligned}
            \Gamma\left(\frac{2r}{k},2Q^{-1}\left(\frac{r}{k},\ci e^{\tau_{l,v_i}}\right)\right)&\leq \Gamma\left(\frac{2r}{k}\right)\exp\left(-2 Q^{-1}\left(\frac{r}{k},\ci e^{\tau_{l,v_i}}\right)\right)\\
    &\leq\Gamma\left(\frac{2r}{k}\right)\exp\left(-2 \Gammarkp^{k/r}\log\left(\frac{r}{k} c e^{-\tau_{l,v_i}}\right)\right)\\
    &=\Gamma\left(\frac{2r}{k}\right)\left(\frac{k}{r}\right)^{2\Gammarkp^{k/r}}\left(\ci e^{\tau_{l,v_i}}\right)^{2\Gammarkp^{k/r}}\\
    &\leq \Gamma\left(\frac{2r}{k}\right)\left(\frac{k}{r}\right)^{2\Gammarkp^{k/r}}\left(\ci e^{\tau_{l,v_i}}\right)^{\Gammarkp^{k/r}}
    \end{aligned}
\end{equation}
where the last step uses that $0\leq\ci e^{\tau_{l,v_i}}\leq 1$ in the domain of integration and thus the remaining randomness vanishes by the same argument as in \eqref{eq_temp_6}.
We conclude that all the randomness of $E(S_3|\mathcal{G}_l)$ vanishes. This proves the lemma.
\end{proof} 

\begin{proof}[Proof of Lemma \ref{Lemma_ExpVarS}.]
For the expectation of the variance we aim to use the calculations of the corresponding lemma in the 1-cut case.
We start with $S_1$ by bounding $\P(\hat{\xi}_v>x|\mathcal{G}_L).$
\begin{align*}
   \P(\hat{\xi}_v>x|\mathcal{G}_L)
    &=\frac{1}{m}Q^{-1}\left(\frac{r}{k},\frac{nx}{\Gamma(r/k)m\hat{n}_v}\right)\\
    &\leq \frac{1}{m}\log_+\left(\frac{\Gamma(r/k)m\hat{n}_v}{nx}\right)\\
    &=\frac{\log \Gamma(r/k)}{m}+\frac{1}{m}\log_+\left(\frac{m\hat{n}_v}{nx}\right)\\
    &=\frac{1}{m}\log_+\left(\frac{m\hat {n}_v}{nx}\right)+O(m^{-1}).
\end{align*}
But $\frac{1}{m}\log_+\left(\frac{m\hat{n}_v}{nx}\right)$ is exactly $\P(\hat{\xi}_v>x|\mathcal{G}_L)$ when $k=1$ so following the calculations onwards from \cite[Equation (115)]{1cut_Holmgren_arxiv} we only need to check that
\[O\left(\sum_{d=l}^L \sum_{d(v)=d}\frac{1}{x^2}\prod_{j=1}^d W_j^2\right)=o(1),\]
which holds since $\E(W_{j}^2)<1/b$.

Again, \[\E(\hat{\xi}_v\cdot \mathbf{1}(\hat{\xi}_v<h)|G_L)\sim G_2(\Gamma(r/k)me^{-\tau_v}\wedge h, \tau_v)\]
with 
\[G_2(x,\tau_v)=e^{-\tau_v}\Gamma\left(\frac{r}{k}+1,Q^{-1}\left(\frac{r}{k},\frac{x}{\Gamma\left(\frac{r}{k}\right)m}e^{\tau_v}\right)\right)-\frac{x}{m}Q^{-1}\left(\frac{r}{k},\frac{x}{\Gamma\left(\frac{r}{k}\right)m}e^{\tau_v}\right)\]
The key point now is to show that this is at most $\frac{\hat{n_v}}{n}$, in which case the rest follows from the 1-cut case. The second term in the expression above is positive and so subtracting it makes the expression smaller; we can therefore safely ignore it. The upper incomplete gamma function is maximized when the second argument is 0 (giving the regular gamma function), so
\[e^{-\tau_v}\Gamma\left(\frac{r}{k}+1,Q^{-1}\left(\frac{r}{k},\frac{x}{\Gamma\left(\frac{r}{k}\right)m}e^{\tau_v}\right)\right)\leq \Gamma\left(\frac{r}{k}+1\right)e^{-\tau_v}\leq \frac{\hat{n_v}}{n}.\]

The last remaining $S_3$ follows exactly as in the 1-cut case, noting that
\[\Var(\hat{\xi}_v\cdot \mathbf{1}(\hat{\xi}_v<h))\leq \E(\hat{\xi}_v^2\cdot \mathbf{1}(\hat{\xi}_v<h))\leq h\,\E(\hat{\xi}_v\cdot \mathbf{1}(\hat{\xi}_v<h)).\]
\end{proof}

\appendix
\section{Appendix}\label{appendix}
\subsection{Gamma functions}
Some important definitions and preliminary results are in order.
For $a>0$ we let $\Gamma(a)$ be the gamma function \cite[5.2.1]{NIST}, i.e.,
\begin{equation}
    \Gamma(a):=\int_0^\infty e^{-t}t^{a-1}dt.
\end{equation}
The gamma function extends the factorial to the positive reals, albeit shifted. We have that $\Gamma(n)=(n-1)!$ for $n\in\N$. We define the upper and lower incomplete gamma functions $\Gamma(a,x)$ and $\gamma(a,x)$ \cite[8.2]{NIST} by restricting the domain of integration 
\begin{equation}
    \Gamma(a,z):=\int_z^\infty e^{-t} t^{a-1}dt,\quad \gamma(a,z):=\int_0^z e^{-t}t^{a-1}dt
\end{equation}
where, again, $a>0$. From this we directly get the relation $\Gamma(a,z)+\gamma(a,z)=\Gamma(a)$. When restricting the integral to an interval $(z_0,z_1)$ we can express it as a difference of incomplete gamma functions (upper or lower). We will use the notation
\begin{equation}
    \Gamma(a,z_0,z_1):=\Gamma(a,z_0)-\Gamma(a,z_1).
\end{equation}
The regularised upper incomplete gamma function $Q(a,x):=\Gamma(a,x)/\Gamma(a)$, \cite[8.2]{NIST}, takes values in $(0,1)$ and its inverse with respect to $x$ is denoted $Q^{-1}(a,x)$. From its definition an important special case, especially when comparing to the 1-cut case, is $Q(1,x)=e^{-x}$ and $Q^{-1}(1,x)=-\log(x)$. These behaviours are similar for other values of $a$ for which we have the following bounds. For $a\in (0,1]$ and $z\geq 0$ 
\begin{equation}
    \label{eq_Gamma_ineq}
    \Gamma(a,z)\leq \Gamma(a)(1-(1-e^{-z})^a)\leq \Gamma(a)e^{-z}
\end{equation}
for the upper incomplete gamma function and, implied by this, for $y\in(0,1]$
\begin{equation}\label{eq_Qi_ineq}
 \Gamma(1+a)^{1/a}\log\left(\frac{a}{y}\right)\leq   Q^{-1}(a,y)\leq \log_+\left(\frac{1}{1-(1-y)^{1/a}}\right)\leq \log_+\frac{1}{y}
\end{equation}
for the inverse of the regularised upper incomplete gamma function, where $\log_+x:=\max\{\log x,0\}$.
The following two expansions are needed in the construction of the triangular array in Section 3.

\begin{lemma}\label{expansion_lemma_1}
For positive integers $d$ and $k$ we have
\begin{equation}\label{eq_expansion_theta}
\begin{aligned}
        \frac{e^{-x}}{Q(k,x)} \left(\exp\left(\frac{x^k}{k!}\right)Q(k,x)\right)^{d}=&1+\frac{x^k}{k!}+\sum_{j=1}^k \frac{(-1)^jx^j}{j!}+\sum_{j=1}^k\sum_{q=j}^k \theta(j,q) d^j x^{jk+q}\\
        &+O\left(x^{k+1}+d^{k+1}x^{(k+1)^2}+dx^{2k+1}\right)    
\end{aligned}
\end{equation}
uniformly for $0\leq x\leq 1$ such that $dx^{k+1}\leq 1$ with an implied constant depending only on $k$,
and constants
\begin{equation}
    \theta(j,q):=\frac{(-1)^j}{\left((k-1)!\right)^j}\sum_{i=0}^q \frac{(-1)^{q-i} }{i! (q-i)!}B_{i,j}\left(\rho_1,\ldots,\rho_k\right)
\end{equation}
where $\rho_l=\frac{(-1)^l}{k+l}$ for $1\leq l\leq k-1$ and $\rho_k=\frac{1+(-1)^k}{2k}$.

\end{lemma}
\begin{remark}
    The constants $\theta(j,q)$ are the constants $C_6(j,b)$ from \cite{Cai2018CuttingRN_kcut_CaiHolmgren} with $b=jk+q$. Consequently, the constants $C_5(j,b)$ from \cite{Cai2018CuttingRN_kcut_CaiHolmgren} equals $\Tilde{\theta}(j,q)$, which are defined below.
\end{remark}
\begin{proof}
    We begin by showing that
     \begin{equation}\label{eq_expansionLemma_e_over_Q}
     \frac{e^{-x}}{Q(k,x)}=1+\frac{x^k}{k!}+\sum_{j=1}^k \frac{(-1)^jx^j}{j!}+O(x^{k+1}).
 \end{equation}
 When $k$ is a positive integer, by \cite[8.4.10]{NIST},
    \[Q(k,x)=e^{-x}\sum_{j=0}^{k-1}\frac{x^j}{j!}.\]
Using this, we calculate
\begin{align*}
        \frac{e^{-x}}{Q(k,x)}&=\frac{e^{-x}}{e^{-x}\sum_{j=0}^{k-1}\frac{x^j}{j!}}\\
        &=\frac{1}{e^x-\frac{x^k}{k!}-\sum_{j=k+1}^\infty\frac{x^j}{j!}}\\
        &=e^{-x}\frac{1}{1-e^{-x}(\frac{x^k}{k!}+O(x^{k+1}))}\\
        &=e^{-x}\frac{1}{1-\frac{x^k}{k!}+O(x^{k+1})}\\
        &=\left(1+\sum_{j=1}^\infty \frac{(-1)^j x^j}{j!}\right)\left(1+\frac{x^k}{k!}+O(x^{k+1})\right)\\
        &=1+\frac{x^k}{k!}+\sum_{j=1}^k \frac{(-1)^j x^j}{j!}+O(x^{k+1})
    \end{align*}
    proving \eqref{eq_expansionLemma_e_over_Q}.
    Next, by the series expansion of $Q(k,x)$ given by \cite[8.7.3]{NIST}, for $0\leq x\leq 1$,
    \begin{equation}
    \begin{aligned}
        \exp\left(\frac{x^k}{k!}\right)Q(k,x)&=1-\sum_{j=1}^k \frac{x^k (-x)^j}{(k-1)! j! (k+j)}-\frac{x^{2k}}{2(k!)^2}+O\left(x^{2k+1}\right)\\
        &=1-\frac{x^k}{(k-1)!} \sum_{j=1}^k c_j x^j+O\left(x^{2k+1}\right).
    \end{aligned}
    \end{equation}
    for coefficients $c_j=\frac{(-1)^j}{j! (k+j)}$ for $1\leq j\leq k-1$ and $c_k=\frac{1+(-1)^k}{2k\, k!}$.
    Using this with the goal of rewriting \[ \left(\exp\left(\frac{x^k}{k!}\right)Q(k,x)\right)^d=\exp d\log  \left(\exp\left(\frac{x^k}{k!}\right)Q(k,x)\right)\]
    we expand the logarithm, again with $0\leq x\leq 1$,
    \[\log\left(1-\left(\frac{x^k}{(k-1)!} \sum_{j=1}^k c_j x^j+O\left(x^{2k+1}\right)\right)\right)=-\frac{x^k}{(k-1)!} \sum_{j=1}^k c_j x^j+O\left(x^{2k+1}\right).\]
    Then, for $x$ such that $dx^{k+1}\leq 1$,
    \[\exp\left(-d\frac{x^k}{(k-1)!} \sum_{j=1}^k c_j x^j+O\left(d x^{2k+1}\right)\right)=\sum_{j=0}^\infty \frac{\left(-d\frac{x^k}{(k-1)!} \sum_{q=1}^k c_q x^q\right)^j}{j!}+{O\left(d x^{2k+1}\right)}.\]
    Now, since $|-d\frac{x^k}{(k-1)!} \sum_{q=1}^k c_q x^q|$ is bounded by some constant $C$, 
    \[\sum_{j={k+1}}^\infty\frac{\left(-d\frac{x^k}{(k-1)!} \sum_{q=1}^k c_q x^q\right)^j}{j!}\leq \left|-d\frac{x^k}{(k-1)!} \sum_{q=1}^k c_q x^q\right|^{k+1}\sum_{j=0}^\infty\frac{C^j}{j!}=O\left(d^{k+1}x^{(k+1)^2}\right). \]
    We can therefore truncate the expansion at $k$ and we have
     \begin{equation}
         \left(\exp\left(\frac{x^k}{k!}\right)Q(k,x)\right)^d=\sum_{j=0}^k \frac{(-1)^j d^j x^{jk}}{j!\left((k-1)!\right)^j}\left(\sum_{q=1}^k c_q x^q\right)^j +O\left(d^{k+1}x^{(k+1)^2}+dx^{2k+1}\right).
    \end{equation}
    
    We can then conclude that the coefficients of $d^jx^{jk+q}$ in the expansion of $\left(\exp\left(\frac{x^k}{k!}\right)Q(k,x)\right)^d$ equals
    \begin{equation}
       \Tilde{\theta}(j,q):= \frac{(-1)^j}{\left((k-1)!\right)^j q!}B_{q,j}\left(\rho_1,\ldots,\rho_k\right),
    \end{equation}
   where $\rho_l=\frac{(-1)^l}{k+l}$ for $1\leq l\leq k-1$ and $\rho_k=\frac{1+(-1)^k}{2k}$. Here $B_{q,j}$ are the Bell polynomials, see e.g. \cite{Comtet}. So, in this notation,
    \begin{equation}\label{eq_tildetheta_expansion}
          \left(\exp\left(\frac{x^k}{k!}\right)Q(k,x)\right)^d=1+\sum_{j=1}^k\sum_{q=j}^k \Tilde{\theta}(j,q) d^j x^{jk+q}+O\left(d^{k+1}x^{(k+1)^2}+dx^{2k+1}\right).
    \end{equation}
    Multiplying and expanding \eqref{eq_expansionLemma_e_over_Q} and \eqref{eq_tildetheta_expansion} we get \eqref{eq_expansion_theta} after omitting small order terms and noticing that
    \begin{equation*}
        \theta(j,q)=\sum_{i=0}^q \frac{(-1)^{q-i}}{(q-i)!}\Tilde{\theta}(j,i).
    \end{equation*}
    \end{proof}

\subsection{Integrals}
In this section we state useful results needed to handle the integrals related to the convergence of the triangular array.
Let $a=\frac{r}{k}$ and define $Q_i:=Q^{-1}(a,\ci e^t)$ for readability.
First, a list of identities that either follow from the definitions of the gamma and incomplete gamma function, or can be found in \cite[8.8]{NIST}.
\begin{lemma} For any $a>0$ we have the following identities
    \begin{itemize}
        \item $\Gamma(a+1)=a\Gamma(a)$
        \item $\Qi '=-\ci e^t\Gamma(a)e^\Qi \Qi^{1-a}$
        \item $\Gamma(a,0)=\Gamma(a)$
        \item $Q^{-1}(a,1)=0$
        \item $\Gamma(a,\Qi)=\Gamma(a)\ci e^t$
    \end{itemize}
\end{lemma}

\begin{lemma}
    Let $u$, $v\neq 0$ and $s$ be constants. Then
        \begin{align*}
        &(u+v)\int_0^{\log c} e^{(u+v)t}e^{-\Qi}\Qi^{a+s}dt=\\ \ci &\Gamma(a)\left((a+s)\int_0^{\log c} e^{(u+v+1)t}\Qi^s d t-\int_0^{\log c} e^{(u+v+1)t}\Qi^{s+1}dt+O\left(c^{1-\Gamma(a+1)^{1/a}}\log^{a+s} c\right)\right)
    \end{align*}
\end{lemma}
\begin{proof}
    Set $f=e^{ut}e^{-\Qi}\Qi^{a+s}$. Then 
    \begin{align*}
        \frac{d}{dt}f=&f\cdot (u-\Qi'+(a+s)\Qi'\Qi^{-1})\\
        &=uf+\ci\Gamma(a)\Qi^{s+1}e^{(u+1)t}-\ci\Gamma(a)(a+s)\Qi^se^{(u+1)t}.
    \end{align*}
    Integrating by parts
    \begin{equation*}
        \int_0^{\log c}e^{vt}f=\frac{e^{vt}f}{v}\bigg|_0^{t=\log c}-\frac{1}{v}\int_0^{\log c}e^{vt}\left(\frac{d}{dt}f\right)dt.
    \end{equation*}
    The contribution of $\frac{e^{vt}f}{v}$ as $t\to 0$ needs some extra care. On $(0,1]$ we can use both bounds of \eqref{eq_Qi_ineq} to get that $f=O\left(c^{-\Gamma(a+1)^{1/a}}\log^{a+s} c\right)$.
    Noting that $f(\log c)=0$ since $Q^{-1}(a,1)=0$ and reshuffling terms then proves the statement.
\end{proof}
\begin{corollary}\label{corollary_easy_integral}
    Setting $u=1$, $v=-1$ yields
    \[(a+s)\int_0^{\log c}e^t\Qi^sdt=\int_0^{\log c}e^t\Qi^{s+1}dt+O\left(c^{1-\Gamma(a+1)^{1/a}}\log^{a+s}c\right)\]
    for any $s$, and in particular
    \begin{equation}
        \int_0^{\log c}e^t\Qi dt=a\int_0^{\log c}e^t+o(c)=ac+o(c).
    \end{equation}
\end{corollary}
The next lemma seems very specific.
\begin{lemma}\label{lemma_very_specific_integral_difference}
We have
\begin{equation*}
      2^{1-2a}m\int_0^{\log c}e^{-t}\Gamma(2a,2\Qi)dt-2h\int_0^{\log c}e^{-\Qi}\Qi^adt=-h2^{1-2a}\frac{\Gamma(2a)}{\Gamma(a)}+o(1). 
\end{equation*}
\end{lemma}
\begin{proof}
    By integration by parts and recalling that $e^{-t}\Gamma(2a,2\Qi)\bigg|_{t=0}=o(1)$ we get
    \begin{align*}
        \int_0^{\log c}e^{-t}\Gamma(2a,2\Qi)&=-e^{-t}\Gamma(2a,2\Qi)\bigg|_0^{t=\log c}+\int_0^{\log c}e^{-t}\left(\frac{d}{dt}\Gamma(2a,2\Qi)\right)dt\\
        &=-\ci\Gamma(2a)+o(1)+2^{2a}\Gamma(a)\ci\int_0^{\log c}e^{-\Qi}\Qi^adt.
    \end{align*}
    recalling that $c=\frac{\Gamma(a)m}{h}$ and plugging the identity above into the left-hand side of the expression in the lemma yields the wanted right hand side after simplifying.
\end{proof}
\begin{lemma}\label{lemma_integral_give_Psi}
We have the following integral identity:
    \begin{equation}
         \int_0^{\log c}\Gamma\left(a+1,\Qi\right)dt= \Gamma(a+1) \Psi_a+o(1).
    \end{equation}
\end{lemma}
\begin{proof}
    A change of variables $\ci e^t=x$ and integration by parts, using that the derivative of $aQ(a+1,Q^{-1}(a,x))$ is $Q^{-1}(a,x)$, yields the desired formula.
\end{proof}
\subsection{Discussion regarding the constant \texorpdfstring{$\Psi_{r/k}$}{Ψ}}

By the above lemma $\int_0^{\log c}\Gamma(a+1,Q_i)dt=\Gamma(a+1)\Psi_a$. But there are a multitude of ways of defining the constant $\Psi_{r/k}$. A change of variables, regularizing and taking the limit yields a family of integrals that could be used as alternate definitions. We recall that $a=\frac{r}{k}$.
\begin{lemma}
There are multiple possible integrals that could be used to define $\Psi_a$, in particular, we have the following identities:
\begin{align}
&-\frac{1}{\Gamma(a+1)}\int_0^\infty x^{a}e^{-x}\log Q\left(a,x\right) dx =:\Psi_a\label{eq_Psi_def}\\
    &\int_0^1 \frac{Q(a+1,Q^{-1}(a,x))}{x}dx=\Psi_a\\
       & \int_0^1  Q^{-1}(a,x)\log x\,dx=-a\Psi_a\label{eq_Psi_variant_3}\\
   &\int_0^\infty \frac{\Gamma(a+1,x)}{\Gamma(a,x)}x^{a-1}e^{-x}dx=\Gamma(a+1)\Psi_a\\
   &\int_0^\infty \frac{x^{2a-1}e^{-2x}}{\Gamma(a,x)}dx=\Gamma(a+1)(\Psi_a-1).
\end{align}
\end{lemma}
\begin{proof}
    The derivative of $aQ(a+1,Q^{-1}(a,x))$ is $Q^{-1}(a,x)$. Integrating \eqref{eq_Psi_def} by parts and handling the boundary term gives the first result. For the next, a change of variables is enough. Integrating by parts and using the recursion for $\Gamma(a+1,x)$ gives the remaining two.
\end{proof}

We start by showing that $\Psi_a$ is indeed a constant.
\begin{lemma}\label{lemma_Psi_is_constant}
   For any $a=\frac{r}{k}\in (0,1]$ the integral in \eqref{eq_def_Psi} converges. Hence, $\Psi_a$ is a constant.
\end{lemma}

\begin{proof}
    We use the representation in \eqref{eq_Psi_variant_3}. Now by \eqref{eq_Qi_ineq}
    \begin{equation*}
                \Psi_a=-\frac{1}{a}\int_0^1 Q^{-1}(a,x)\log x\,dx
        \leq -\frac{1}{a}\int_0^1 \log_+(1/x) \log x
        =\frac{1}{a}\int_0^1 \log^2 x\,dx
        =\frac{2}{a}.
    \end{equation*}
\end{proof}

The case $r=k=1$ corresponding to the 1-cut is straightforward to calculate.
\begin{lemma}\label{lemma_Psi_is_2}
    When $r=k=1$ we have $\Psi_{r/k}=\Psi_1=2$.
\end{lemma}
\begin{proof}
    Inserting $r=k=1$ into \eqref{eq_def_Psi} and using that $\Gamma(1,x)=e^{-x}$
\begin{equation*}
     -\int_0^\infty x e^{-x}\log \Gamma(1,x) dx=-\int_0^\infty xe^{-x}\log{e^{-x}}=\Gamma(3)=2.
\end{equation*}
\end{proof}

We have been unable to find a closed expression for the constant $\Psi_{r/k}$.
\section*{Acknowledgements}
We would like to thank Xing Shi Cai for inspiring discussions. We thank Johan Björklund for helping with the illustrations and Jasper Ischebeck for helpful comments on the draft.

\bibliography{refs}

\end{document}

%% file: images/botnet.tex
\begin{figure}
    \centering

\begin{tikzpicture}[
  level distance=2cm,
  sibling distance=2cm,
  every node/.style={ },
  edge from parent/.style={draw, -}
]

\node { \includegraphics[width=1.5 cm]{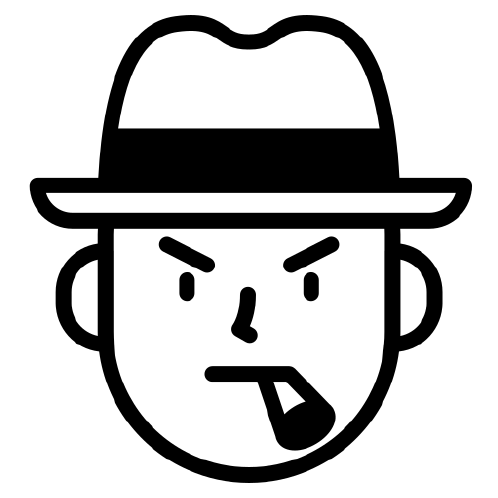} }
  child {node[cross out, draw=red, line width=5 pt] {\includegraphics[width=1 cm]{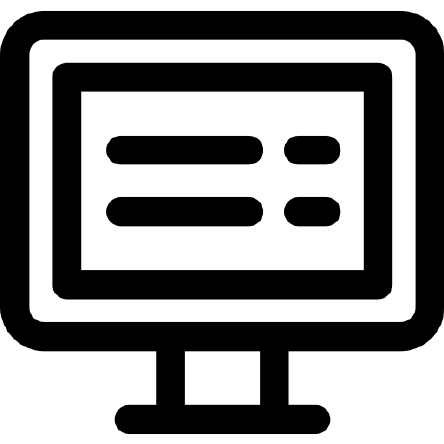} }
        child{node {\includegraphics[width=1 cm]{bot.pdf} }}
        child{node[strike out, draw=red, line width=5 pt] {\includegraphics[width=1 cm]{bot.pdf} }}
        child{node {\includegraphics[width=1 cm]{bot.pdf} }
            child{node {\includegraphics[width=1 cm]{bot.pdf} }}
            child{node[strike out, draw=red,line width=5 pt] {\includegraphics[width=1 cm]{bot.pdf} }}
            child{node {\includegraphics[width=1 cm]{bot.pdf} }}}}
    child[missing]{}
    child{node{\includegraphics[width=1 cm]{bot.pdf} }}
    child[missing]{}
    child{node[strike out, draw=red, line width=5 pt] {\includegraphics[width=1 cm]{bot.pdf} }
        child{node {\includegraphics[width=1 cm]{bot.pdf} }}
        child{node {\includegraphics[width=1 cm]{bot.pdf} }}
        child{node[strike out, draw=red, line width=5 pt] {\includegraphics[width=1 cm]{bot.pdf} }}
    };

\end{tikzpicture}
\begin{tikzpicture}[
  level distance=2cm,
  sibling distance=2cm,
  every node/.style={},
  edge from parent/.style={draw, -}
]

\node { \includegraphics[width=1.5 cm]{images/botmaster_classic.pdf} }
  child {node[opacity=0] {\includegraphics[width=1 cm]{bot.pdf} } edge from parent[draw=none]
        child{node[opacity=0] {\includegraphics[width=1 cm]{bot.pdf} }edge from parent[draw=none]} 
        child[missing]{}
        child[missing]{}}
    child[missing]{}
    child{node{\includegraphics[width=1 cm]{bot.pdf} }}
    child[missing]{}
    child{node[strike out, draw=red, line width=5 pt] {\includegraphics[width=1 cm]{bot.pdf} }
        child{node {\includegraphics[width=1 cm]{bot.pdf} }}
        child{node {\includegraphics[width=1 cm]{bot.pdf} }}
        child{node[strike out, draw=red, line width=5 pt] {\includegraphics[width=1 cm]{bot.pdf} }}
    };

\end{tikzpicture}

    \caption{A botnet where hits are marked with a red strike and $k=2$. In the first picture a bot has been hit twice, and so it disappears from the network resulting in the second picture.}
    \label{fig_botnet}
\end{figure}

%% file: images/TIKZtree.tex
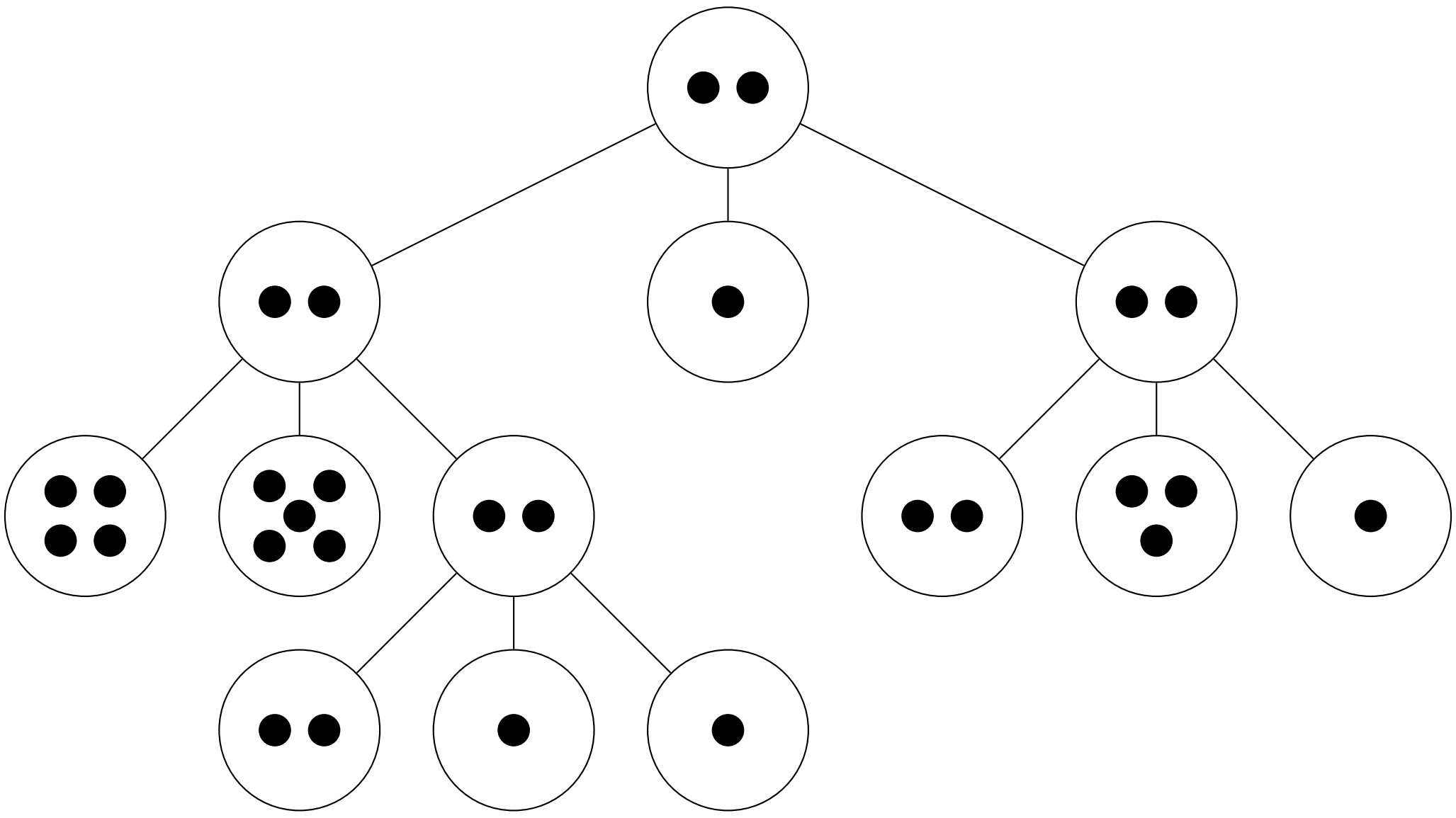
\begin{figure}
    \centering

\begin{tikzpicture}[
  level distance=2cm,
  sibling distance=2cm,
  every node/.style={circle, draw, minimum size=1.5 cm, inner sep=2pt},
  edge from parent/.style={draw, -}
]

\tikzset{
  pics/balls/.style n args={1}{
    code={
      \def\n{#1}
          \ifnum\n=0
    \else\ifnum\n=1
        \fill (0,0) circle (4.3pt);
    \else\ifnum\n=2
        \fill (0-0.23,0) circle (4.3pt);
        \fill (0+0.23,0) circle (4.3pt);
    \else\ifnum\n=3
        \fill (0-0.23,0+0.0) circle (4.3pt);
        \fill (0+0.23,0+0.0) circle (4.3pt);
        \fill (0,0-0.46) circle (4.3pt);
    \else\ifnum\n=4
        \fill (0-0.23,0+0.23) circle (4.3pt);
        \fill (0+0.23,0+0.23) circle (4.3pt);
        \fill (0-0.23,0-0.23) circle (4.3pt);
        \fill (0+0.23,0-0.23) circle (4.3pt);
    \else\ifnum\n=5
        \fill (0-0.28,0+0.28) circle (4.3pt);
        \fill (0+0.28,0+0.28) circle (4.3pt);
        \fill (0-0.28,0-0.28) circle (4.3pt);
        \fill (0+0.28,0-0.28) circle (4.3pt);
        \fill (0,0) circle (4.3pt);
    \else
    \fi\fi\fi\fi\fi
    }
  }
}

\node { \tikz \pic{balls={2}}; }
  child {node {\tikz \pic{balls={2}}; }
        child{node {\tikz \pic{balls={4}};}}
        child{node {\tikz \pic{balls={5}};}}
        child{node {\tikz \pic{balls={2}};}
            child{node {\tikz \pic{balls={2}};}}
            child{node {\tikz \pic{balls={1}};}}
            child{node {\tikz \pic{balls={1}};}}}}
    child[missing]{}
    child{node{\tikz \pic{balls={1}};}}
    child[missing]{}
    child{node{\tikz \pic{balls={2}};}
        child{node {\tikz \pic{balls={2}};}}
        child{node {\tikz \pic{balls={3}};}}
        child{node {\tikz \pic{balls={1}};}}
    }

;

\end{tikzpicture}

        \caption{A split tree with $b=3$, $s=5$, $s_0=2$, $s_1=1$ and $n=28$.}
    \label{fig:placeholder}
\end{figure}